\documentclass[11pt]{amsart}

\usepackage{amsmath,amssymb,amsthm,mathrsfs}
\usepackage[margin=1.15in]{geometry}
\usepackage[colorlinks=true,linkcolor=blue,citecolor=blue,urlcolor=blue]{hyperref}

\numberwithin{equation}{section}

\newtheorem{theorem}{Theorem}[section]
\newtheorem{lemma}[theorem]{Lemma}
\newtheorem{proposition}[theorem]{Proposition}
\newtheorem{corollary}[theorem]{Corollary}

\theoremstyle{remark}
\newtheorem{remark}[theorem]{Remark}

\newcommand{\C}{\mathbb{C}}
\newcommand{\D}{\mathbb{D}}
\newcommand{\N}{\mathbb{N}}
\newcommand{\R}{\mathbb{R}}
\newcommand{\T}{\mathbb{T}}
\newcommand{\Z}{\mathbb{Z}}
\newcommand{\HH}{\mathscr{H}}
\newcommand{\DD}{\mathcal{D}}
\newcommand{\E}{\mathbb{E}}
\newcommand{\Prob}{\mathbb{P}}
\newcommand{\Var}{\operatorname{Var}}
\newcommand{\BMOA}{\operatorname{BMOA}}
\newcommand{\VMOA}{\operatorname{VMOA}}
\newcommand{\ess}{\mathrm{e}}

\title[Sharp coefficient criteria for Volterra operators]{Sharp coefficient criteria for Volterra operators on Hardy spaces of Dirichlet series}

\author[M. Li]{Mingyang Li}
\address{School of Mathematics and Statistics, Wuhan University, Wuhan 430072, China}
\email{2023302012016@whu.edu.cn}

\author[M. Wang]{Maofa Wang}
\address{School of Mathematics and Statistics, Wuhan University, Wuhan 430072, China}
\email{mfwang.math@whu.edu.cn}

\date{\today}

\begin{document}

\begin{abstract}
We investigate coefficient criteria for the boundedness, compactness, and essential norms of Volterra operators $T_g$ acting on the Hardy spaces $\HH^p$ ($0 < p < \infty$) of Dirichlet series. First, we construct an explicit critical weight $W_*(n)$ and prove that on $\HH^2$ the uniform coefficient estimate $\|T_g\|_{\HH^2 \to \HH^2} \lesssim (\sum_{n \ge 2} |b_n|^2 W_*(n))^{1/2}$ holds and guarantees compactness for infinite symbols with finite weighted norm, while for every positive weight $W$ satisfying $W(n)/W_*(n) \to 0$ the uniform estimate fails and there exists a single symbol $g$ absolutely convergent in $\C_0$ with finite $W$-weighted norm such that $T_g$ is unbounded. From the asymptotic expansion of $W_*$, we close the $\sqrt{2}$-gap left in Theorem~4.3 of Brevig, Perfekt and Seip and determine the exact critical thresholds for three families of exponential weights ($c \le 2$, $\beta \le -2$, and $\eta < -3$), as well as the exact power and iterated-logarithm exponents outside the exponential factor. Second, we prove that the very same weight $W_*$ is the common sharp critical weight on $\HH^p$ for every $0 < p < \infty$, by establishing a $p$-independent distance-weighted harmonic Carleson estimate via a unit-norm tensorization on large prime coordinates and geometric frequency decomposition, together with a shifted analytic power transfer for the lower bound. Third, keeping $W_*$, we relax the global sum condition to a unit-scale block condition along $t(n) = (\log n \log_2 n)^{1/4}$ and prove that it yields sharp operator norm and essential norm upper bounds on $\HH^p$ for every $0 < p < \infty$, that the unit block scale cannot be shrunk to zero at infinity, and that compactness for all finite $p$ does not extend to $\HH^\infty$. Finally, for a class of $2$-homogeneous symbols supported on separated prime blocks, we establish a complete matrix characterization of boundedness and compactness on $\HH^p$ (requiring $g \in \HH^2$ together with the $\ell^\infty \to \ell^2$ block matrix norms) that is the same for every $0 < p < \infty$, together with matching operator norm and essential norm estimates (with comparison constants depending on $p$), and construct pairs of symbols with identical coefficient moduli such that one induces an operator unbounded on every $\HH^p$ while the other induces an operator compact on every $\HH^p$.
\end{abstract}

\maketitle

\section{Introduction}

Let $\D$ be the unit disk of the complex plane $\C$ and $\T := \partial \D$ be the unit circle. On the classical Hardy space $H^2(\D)$, the Volterra operator $f \mapsto \int_0^z f(w) g'(w) \, dw$ is bounded if and only if $g \in \BMOA(\D)$, and compact if and only if $g \in \VMOA(\D)$ (see \cite{Pommerenke1977,AlemanSiskakis1995,AlemanCima2001} and \cite[Section~1]{BPS2019}).

The situation for Hardy spaces of Dirichlet series turns out to be substantially different. Let $\T^\infty$ be the countably infinite-dimensional torus equipped with normalized Haar measure $m_\infty$, identified with the group of completely multiplicative characters $\chi : \N \to \T$. For a Dirichlet polynomial $f(s) = \sum_{n=1}^{N} a_n n^{-s}$ and $0 < p < \infty$, the Hardy space $\HH^p$ (introduced in \cite{HLS1997} for $p = 2$, in \cite{Bayart2002} for $1 \le p < \infty$, and in \cite[Section~2.1]{BBSS2019} for $0 < p < 1$) is the completion of Dirichlet polynomials with respect to the (quasi-)norm
\[
\|f\|_{\HH^p} := \left(\int_{\T^\infty} |f_\chi(0)|^p \, dm_\infty(\chi)\right)^{1/p}, \qquad f_\chi(s) := \sum_{n=1}^{N} a_n \chi(n) n^{-s}.
\]
In particular, $\HH^2$ is the Hilbert space of Dirichlet series $f(s) = \sum_{n=1}^{\infty} a_n n^{-s}$ with $\|f\|_{\HH^2}^2 = \sum_{n=1}^{\infty} |a_n|^2 < \infty$, for which the monomials $\{n^{-s}\}_{n \ge 1}$ form an orthonormal basis. We also denote by $\HH^\infty$ the Banach algebra of bounded Dirichlet series on $\C_0 := \{s \in \C : \operatorname{Re}(s) > 0\}$ equipped with $\|f\|_{\HH^\infty} := \sup_{s \in \C_0} |f(s)|$. For a Dirichlet series symbol $g(s) = \sum_{n=2}^{\infty} b_n n^{-s}$ (the constant term of $g$ plays no role), the Volterra operator $T_g$ is defined in a right half-plane of convergence by
\begin{equation}\label{eq:Tg-def}
T_g f(s) := -\int_s^{+\infty} f(w) g'(w) \, dw.
\end{equation}
Brevig, Perfekt and Seip \cite{BPS2019} initiated the systematic study of $T_g$ on $\HH^p$, characterizing boundedness via a Carleson embedding of vertical limits \cite[Theorem~5.1]{BPS2019} (see also the correction \cite{BP2023}). Area operator methods have subsequently been developed to establish boundedness—including a direct proof that $g \in \BMOA(\C_0)$ is sufficient for boundedness \cite[Theorem~4.1]{CWY2025}—as well as essential norm and compactness characterizations \cite[Theorem~6.2]{CWY2026}.

Alongside function-theoretic criteria, Brevig, Perfekt and Seip \cite[Section~4]{BPS2019} initiated the study of weighted $\ell^2$-estimates for $\|T_g\|_{\HH^2 \to \HH^2}$ in terms of the Dirichlet coefficients $(b_n)_{n \ge 2}$ of $g$, as an $\ell^2$-analogue of Bohr's absolute convergence problem for bounded Dirichlet series \cite{Bohr1913,BohnenblustHille1931}. Given a positive weight $W$ on $\{n \in \N : n \ge 2\}$ and $0 < p < \infty$, we say that $W$ is \emph{feasible on $\HH^p$} (or simply \emph{feasible} when $p = 2$) if there exists a constant $C_{p,W} > 0$, independent of the Dirichlet polynomial $g(s) = \sum_{n \ge 2} b_n n^{-s}$, such that
\begin{equation}\label{eq:uniform-est}
\|T_g\|_{\HH^p \to \HH^p} \le C_{p,W} \left(\sum_{n \ge 2} |b_n|^2 W(n)\right)^{1/2}.
\end{equation}
In \cite[Theorem~4.3]{BPS2019}, they investigated the exponential weight family
\[
W_c(n) := n \exp\big(-c\sqrt{\log n \log_2 n}\big)
\]
on $\HH^2$, proving that $W_c$ is feasible for every $c < 2$, while feasibility requires $c \le 2\sqrt{2}$ (deduced from their sharp estimates for $m$-homogeneous symbols \cite[Theorem~4.2]{BPS2019}). Here and throughout the paper, we write $\log_1 n := \log n$ and $\log_{j+1} n := \log(\log_j n)$ recursively, with the convention that any asymptotic weight formula is used for sufficiently large $n$ and may be assigned arbitrary positive values on finitely many small indices. Comparing this $\sqrt{2}$-gap with the corresponding $\sqrt{2}$-gap in Bohr's $\ell^1$-inequality \cite{BalasubramanianCaladoQueffelec2006,DFOOS2011}—where the sharp necessary condition relies on $L^\infty$-estimates for random trigonometric polynomials—the authors remarked in \cite[Section~4, after Theorem~4.3]{BPS2019} that arguments dealing only with the absolute values of the coefficients of $g$ might not be expected to tell the full story.

The first main contribution of the present paper is to close this $\sqrt{2}$-gap completely and construct a single explicit weight $W_*$ that is optimal for uniform estimates of the form \eqref{eq:uniform-est}, in the sense that any positive weight $W$ satisfying $W(n)/W_*(n) \to 0$ is not feasible. Somewhat surprisingly, the sharp threshold for the weight family in \cite[Theorem~4.3]{BPS2019} turns out to be $c = 2$ (with the endpoint $c = 2$ holding), and the matching lower bound is realized entirely by symbols with nonnegative coefficients, using square-free numbers concentrated near a saddle point together with test polynomials having varying prime powers. Specifically, for sufficiently large $L > 0$, set
\begin{equation}\label{eq:param-intro}
\alpha_L := \frac{\log(2L)}{L}, \qquad u_L := \int_1^L e^{\alpha_L v} \, dv, \qquad E_L := \int_1^L \frac{e^{\alpha_L v}}{v} \, dv.
\end{equation}
Since $u_L$ increases strictly to $+\infty$ for large $L$, the relation
\begin{equation}\label{eq:Q-intro}
Q(u_L) := 2L + \alpha_L u_L - E_L
\end{equation}
uniquely defines a function $Q(u)$ for $u \ge u_{L_0}$ (with a fixed sufficiently large integer threshold $L_0 \ge 2$ chosen so that $\alpha_{L_0} \le 1/4$). We then define the critical weight for $\log n \ge u_{L_0}$ by
\begin{equation}\label{eq:Wstar-intro}
W_*(n) := \frac{n (\log n)^2}{\sqrt{\log_2 n}} \exp\big(-Q(\log n)\big),
\end{equation}
and assign fixed positive values to $W_*(n)$ on the finitely many remaining integers $n \ge 2$ with $\log n < u_{L_0}$. In Section~\ref{sec:sharpness}, we prove that $W_*$ is feasible on $\HH^2$ and that $\sum_{n \ge 2} |b_n|^2 W_*(n) < \infty$ ensures both absolute convergence of $g$ in $\C_0$ and compactness of $T_g$ on $\HH^2$ (Theorem~\ref{thm:Wstar-upper}). Conversely, for every positive weight $W$ satisfying $W(n)/W_*(n) \to 0$ as $n \to \infty$, the uniform estimate \eqref{eq:uniform-est} fails on $\HH^2$; moreover, there exists a single symbol $g$ converging absolutely in $\C_0$ with $\sum_{n \ge 2} |b_n|^2 W(n) < \infty$ such that $T_g$ is unbounded on $\HH^2$ (Theorem~\ref{thm:Wstar-lower}).

Expanding $Q(\log n)^2 / (4 \log n)$ asymptotically in Section~\ref{sec:asymptotics} yields the exact feasibility thresholds for three nested families of exponential weights, as well as the exact polynomial and iterated-logarithm exponents outside $e^{-Q(\log n)}$ (Theorem~\ref{thm:thresholds}):
\begin{enumerate}
\item[(a)] For $W_c(n) = n \exp(-c \sqrt{\log n \log_2 n})$, \eqref{eq:uniform-est} holds if and only if $c \le 2$ (in particular, the endpoint $c = 2$ holds).
\item[(b)] For $W_\beta(n) = n \exp\big(-2\sqrt{\log n (\log_2 n + \log_3 n + \beta)}\big)$, \eqref{eq:uniform-est} holds if and only if $\beta \le -2$ (the endpoint $\beta = -2$ holds).
\item[(c)] For $W_\eta(n) = n \exp\big(-2\sqrt{\log n (\log_2 n + \log_3 n - 2 + (\log_3 n + \eta)/\log_2 n)}\big)$, \eqref{eq:uniform-est} holds if and only if $\eta < -3$ (the endpoint $\eta = -3$ fails).
\item[(d)] For $W_{a,b}(n) = n (\log n)^a (\log_2 n)^{-b} e^{-Q(\log n)}$, \eqref{eq:uniform-est} holds if and only if $a > 2$, or $a = 2$ and $b \le 1/2$.
\end{enumerate}
Moreover, $W_*(n)$ strictly improves upon all three exponential families, in the sense that $W_*(n)/W_{c=2}(n) \to 0$, $W_*(n)/W_{\beta=-2}(n) \to 0$, and $W_*(n)/W_\eta(n) \to 0$ for every $\eta < -3$.

Our second main contribution shows that this critical weight is completely independent of the Hardy exponent $p$: in Section~\ref{sec:Hp}, we prove that $W_*$ is the \emph{common} sharp critical weight on $\HH^p$ for every $0 < p < \infty$ (Theorem~\ref{thm:Hp-common}), so that all four threshold classifications above hold verbatim on every $\HH^p$ (Corollary~\ref{cor:Hp-thresholds}). Since Hilbert-space orthogonality is unavailable for $p \ne 2$, this extension requires a genuinely different harmonic-analysis approach. Following the reduction of Brevig, Perfekt and Seip \cite[Theorem~5.1 and Lemma~5.6]{BPS2019}—who asked in \cite[Section~5.3, after Lemma~5.6]{BPS2019} whether further symbol classes from Sections~3 and~4 satisfy the harmonic Carleson condition, and more generally whether the analytic Carleson condition implies the harmonic one—we establish the $p$-independent $L^2(\T^\infty, m_\infty)$ harmonic Carleson estimate \eqref{eq:harmonic-carleson} for all symbols with finite $W_*$-weighted coefficient norm (encompassing the feasible-weight classes of \cite[Theorem~4.3]{BPS2019}), and in fact for the strictly larger class of symbols with uniformly bounded unit-scale block masses. The proof combines a sharp unit-norm tensorization on large prime coordinates $q > C e^L$ (whose constant stays equal to $1$ independently of the number of active primes) with a distance-weighted tangent estimate, geometric frequency decomposition, and discrete Young's inequality to integrate over $\sigma \in (0, \infty)$ without losing any logarithmic factor. For the matching lower bounds on $\HH^p$, we observe that the one-variable polynomial factors in our $p = 2$ test polynomials have all their zeros on $\T$, so the shifted analytic powers $a^{-s} F^{2/p} \in \HH^p$ transfer $\HH^2$ Carleson and essential-norm lower bounds directly to every $0 < p < \infty$.

Our third main contribution relaxes the global weighted sum $\sum_{n \ge 2} |b_n|^2 W_*(n)$—which always forces compactness by Theorem~\ref{thm:Wstar-upper} (together with \cite[Section~7.1]{BPS2019})—to a block-wise condition using the same weight $W_*$, valid on $\HH^p$ for every $0 < p < \infty$. Define the coordinate $t(n) := (\log n \log_2 n)^{1/4}$ for $n \ge 3$, $t(2) := 0$, and partition the integers $n \ge 2$ into unit blocks
\[
I_0 := \{2\} \cup \{n \ge 3 : 0 \le t(n) < 1\}, \qquad I_m := \{n \ge 3 : m \le t(n) < m + 1\} \quad (m \ge 1),
\]
with block masses $B_m(g) := \sum_{n \in I_m} |b_n|^2 W_*(n)$. In Section~\ref{sec:blocks}, we prove that if $\sup_{m \ge 0} B_m(g) < \infty$, then $g$ converges absolutely in $\C_0$, $T_g$ is bounded on $\HH^p$ for every $0 < p < \infty$, and
\[
\|T_g\|_{\HH^p \to \HH^p} \lesssim_p \Big(\sup_{m \ge 0} B_m(g)\Big)^{1/2}, \qquad \|T_g\|_{\ess, \HH^p \to \HH^p} \lesssim_p \Big(\limsup_{m \to \infty} B_m(g)\Big)^{1/2}
\]
(Theorem~\ref{thm:block-upper}), where $\|T_g\|_{\ess, \HH^p \to \HH^p}$ denotes the essential (quasi-)norm of $T_g$ on $\HH^p$. In particular, $B_m(g) \to 0$ implies compactness of $T_g$ on $\HH^p$ for every $0 < p < \infty$. Thus we obtain the chain of implications
\[
\sum_{m=0}^{\infty} B_m(g) < \infty \implies B_m(g) \to 0 \implies \sup_{m \ge 0} B_m(g) < \infty,
\]
and we construct a single family of block-supported symbols showing that neither implication is reversible and that both norm bounds are sharp on every $\HH^p$ (Proposition~\ref{prop:block-examples}). Furthermore, we prove that the unit block scale in the coordinate $t(n)$ is sharp across all finite exponents: for any partition of $[0, \infty)$ into bounded intervals whose lengths shrink to $0$, there exists a single symbol $g$ with vanishing fine-block masses such that $T_g$ is unbounded on $\HH^p$ simultaneously for every $0 < p < \infty$ (Theorem~\ref{thm:scale-sharp}). By contrast, compactness on every $\HH^p$ ($0 < p < \infty$) does not extend to $p = \infty$: we exhibit a symbol satisfying even $\sum_{n=2}^{\infty} |b_n|^2 W_*(n) < \infty$ whose Volterra operator is compact on every $\HH^p$ ($0 < p < \infty$) yet unbounded on $\HH^\infty$ (Proposition~\ref{prop:Hinfty-fail}).

Finally, in Section~\ref{sec:matrix}, we return to the remark of Brevig, Perfekt and Seip on the limitations of modulus-only criteria for individual symbols. For a class of $2$-homogeneous symbols $g = \sum_r g_r$ supported on well-separated prime blocks $p_{r,i} q_{r,j}$, we establish a complete characterization of boundedness and compactness on $\HH^p$ that is the same for every $0 < p < \infty$: boundedness is equivalent to $g \in \HH^2$ and $\sup_r M_r < \infty$, while compactness is equivalent to $g \in \HH^2$ and $M_r \to 0$, where $M_r$ denotes the $\ell^\infty \to \ell^2$ norm of the $r$-th coefficient block; moreover, the operator norm is comparable to $\|g\|_{\HH^2} + \sup_r M_r$ and the essential norm to $\limsup_r M_r$, with comparison constants depending only on $p$ (Theorem~\ref{thm:matrix}). Applying this characterization to Hadamard matrices produces two $2$-homogeneous symbols $g_+$ and $g_-$ with identical coefficient moduli $|b_{r,ij}^+| = |b_{r,ij}^-|$, both absolutely convergent in $\C_0$, such that $T_{g_+}$ is unbounded on $\HH^p$ for every $0 < p < \infty$, while $T_{g_-}$ is compact on $\HH^p$ for every $0 < p < \infty$ and even fails $\sup_m B_m(g_-) < \infty$ (Theorem~\ref{thm:same-modulus}). Since $1$-homogeneous (prime-supported) symbols with identical moduli are isometrically equivalent on every $\HH^p$ and share the same boundedness, norm, essential norm, and compactness (Remark~\ref{rem:degree-two}), homogeneity degree $2$ is the minimal degree at which phase-dependent separation occurs.

The paper is organized as follows. Section~\ref{sec:prelim} establishes the operator coefficient formula, properties of the critical exponent $Q$, prime sum estimates, and Berry--Esseen short-interval probability bounds. Section~\ref{sec:sharpness} proves the $\HH^2$ upper bound and matching sharpness of $W_*$. Section~\ref{sec:asymptotics} derives the asymptotic expansion of $Q(\log n)^2/(4\log n)$ and the resulting explicit thresholds. Section~\ref{sec:Hp} establishes the distance-weighted harmonic Carleson framework, proves that $W_*$ is the common critical weight on all $\HH^p$ ($0 < p < \infty$), and records the shifted analytic power and essential-norm lower bound lemmas. Section~\ref{sec:blocks} establishes the block-wise boundedness and essential norm estimates, counterexamples, scale sharpness across all finite Hardy exponents, and an example compact for every finite $p$ but unbounded on $\HH^\infty$. Section~\ref{sec:matrix} proves the full-$\HH^p$ matrix characterization for $2$-homogeneous symbols and constructs the same-modulus counterexamples.

Throughout the paper, we write $A \lesssim B$ if $A \le CB$ for an inessential positive constant $C$, $A \lesssim_p B$ when the constant may depend on $p$, and $A \asymp B$ (resp.\ $A \asymp_p B$) if $A \lesssim B \lesssim A$ (resp.\ $A \lesssim_p B \lesssim_p A$). For $\theta \in \R$, we set $\C_\theta := \{s \in \C : \operatorname{Re}(s) > \theta\}$. Unless stated otherwise, $\|T_g\|$ refers to $\|T_g\|_{\HH^2 \to \HH^2}$. For $0 < p < \infty$, the essential (quasi-)norm of a bounded linear operator $T_g : \HH^p \to \HH^p$ is defined by
\[
\|T_g\|_{\ess, \HH^p \to \HH^p} := \inf\big\{\|T_g - K\|_{\HH^p \to \HH^p} : K : \HH^p \to \HH^p \text{ is compact and linear}\big\},
\]
abbreviated as $\|T_g\|_{\ess}$ when $p$ is clear from context.

\section{Preliminaries and concentration estimates}\label{sec:prelim}

In this section, we record the coefficient action of $T_g$, analyze the critical exponent $Q$, and establish the prime sum and short-interval probability estimates needed in the sequel.

\subsection{Operator coefficient formula and feasible weights}

Let $g(s) = \sum_{n=2}^{\infty} b_n n^{-s}$ and $f(s) = \sum_{n=1}^{\infty} a_n n^{-s}$. Integrating \eqref{eq:Tg-def} term by term for Dirichlet polynomials (or in any half-plane where both series and the required derivatives converge absolutely), we obtain the Dirichlet coefficients $[T_g f]_N$ of $T_g f$:
\begin{equation}\label{eq:coeff-formula}
[T_g f]_N = \frac{1}{\log N} \sum_{\substack{k \mid N \\ k \ge 2}} b_k (\log k) \, a_{N/k} \quad (N \ge 2), \qquad [T_g f]_1 = 0.
\end{equation}
From \eqref{eq:coeff-formula}, if a positive weight $W$ satisfies the divisor bound
\[
\sum_{\substack{k \mid N \\ k \ge 2}} \frac{(\log k)^2}{W(k)} \lesssim (\log N)^2 \qquad (N \ge 2),
\]
then applying the weighted Cauchy--Schwarz inequality to \eqref{eq:coeff-formula}, summing over $N \ge 2$, and substituting $N = jk$ yields \eqref{eq:uniform-est} for $p = 2$. This is the basic mechanism used in \cite[Theorem~4.3]{BPS2019}.

Moreover, for any integer $q \ge 2$, \eqref{eq:coeff-formula} shows that $T_{q^{-s}}$ maps the basis vector $j^{-s}$ to $\frac{\log q}{\log(qj)} (qj)^{-s}$. These image vectors are pairwise orthogonal, with weights tending to $0$ as $j \to \infty$ and equal to $1$ at $j = 1$. Hence
\begin{equation}\label{eq:monomial-norm}
\|T_{q^{-s}}\|_{\HH^2 \to \HH^2} = 1,
\end{equation}
and $T_{q^{-s}}$ is a norm limit of finite-rank operators, hence compact on $\HH^2$. In particular, every Dirichlet polynomial symbol induces a compact Volterra operator on $\HH^2$ (see also \cite[Section~7.1]{BPS2019}). Consequently, if a weight $W$ is feasible on $\HH^2$ and an infinite symbol $g(s) = \sum_{n \ge 2} b_n n^{-s}$ satisfies $\sum_{n \ge 2} |b_n|^2 W(n) < \infty$, then testing \eqref{eq:uniform-est} on $n^{-s}$ via \eqref{eq:monomial-norm} gives $W(n) \gtrsim 1$, whence $g \in \HH^2$ converges absolutely in $\C_{1/2}$; moreover, the operators $T_{g_M}$ (associated with the polynomial truncations $g_M$ of $g$) form a Cauchy sequence in operator norm and converge in operator norm to a compact extension of $T_g$ whose coefficients are given by \eqref{eq:coeff-formula}.

\subsection{The critical exponent \texorpdfstring{$Q$}{Q} and the coordinate \texorpdfstring{$t(n)$}{t(n)}}

Fix a sufficiently large integer threshold $L_0 \ge 2$. For $L \ge L_0$, recall from \eqref{eq:param-intro}--\eqref{eq:Q-intro} that
\[
A := \log(2L), \qquad \alpha_L := \frac{A}{L}, \qquad u_L := \int_1^L e^{\alpha_L v} \, dv, \qquad E_L := \int_1^L \frac{e^{\alpha_L v}}{v} \, dv,
\]
and $Q(u_L) := 2L + \alpha_L u_L - E_L$, where all real integrals here and below are taken with respect to Lebesgue measure. Since $e^{\alpha_L L} = 2L$, we have
\begin{equation}\label{eq:uL-exact}
u_L = \frac{2L - e^{\alpha_L}}{\alpha_L} \sim \frac{2L^2}{A}.
\end{equation}
Differentiating \eqref{eq:uL-exact} using $\alpha_L' = (1 - A)/L^2 < 0$ yields
\[
u_L' = \frac{2 - e^{\alpha_L} \alpha_L'}{\alpha_L} - \frac{(2L - e^{\alpha_L}) \alpha_L'}{\alpha_L^2} \sim \frac{4L}{A} \qquad (L \to \infty),
\]
so $u_L$ increases strictly to $+\infty$ with $u_L' \asymp L/A$. Thus $Q(u)$ is uniquely defined on $[u_{L_0}, \infty)$: to evaluate $Q(\log n)$, one determines $L$ uniquely from $u_L = \log n$ and applies \eqref{eq:Q-intro}.

We record the basic concavity and tangent-gap estimates for $Q$.

\begin{lemma}\label{lem:Q-concavity}
For $L \ge L_0$, we have $Q'(u_L) = \alpha_L$ and $-Q''(u_L) = -\alpha_L'/u_L' \asymp A^2 / L^3$. In particular, $Q$ is strictly concave, and for every $L \ge L_0$ the function $u \mapsto Q(u) - \alpha_L u$ attains its unique maximum $2L - E_L$ at $u = u_L$. Moreover, for all $R, L \ge L_0$,
\begin{equation}\label{eq:Q-drop}
2L - E_L - Q(u_R) + \alpha_L u_R = \int_L^R (\alpha_L - \alpha_v) u_v' \, dv \gtrsim |\sqrt{R} - \sqrt{L}|^2,
\end{equation}
with the two-sided estimate $2L - E_L - Q(u_R) + \alpha_L u_R \asymp (R - L)^2 / L$ whenever $L/4 \le R \le 4L$.
\end{lemma}

\begin{proof}
Differentiating $E_L$ with respect to $L$ yields
\[
E_L' = \frac{e^{\alpha_L L}}{L} + \alpha_L' \int_1^L e^{\alpha_L v} \, dv = 2 + \alpha_L' u_L.
\]
Hence differentiating $Q(u_L) = 2L + \alpha_L u_L - E_L$ gives $Q'(u_L) u_L' = \alpha_L u_L'$, so $Q'(u_L) = \alpha_L$. Differentiating once more yields $-Q''(u_L) = -\alpha_L' / u_L' \asymp A^2/L^3 > 0$. Thus $Q$ is strictly concave, and the maximum of $Q(u) - \alpha_L u$ is achieved at $u = u_L$, where its value is $2L - E_L$.

Integrating $\frac{d}{dv}\big(Q(u_v) - \alpha_L u_v\big) = (\alpha_v - \alpha_L) u_v'$ from $L$ to $R$ gives the identity in \eqref{eq:Q-drop}. Since $-\alpha_v' \asymp (\log v)/v^2$ and $u_v' \asymp v/\log v$, we estimate the integral in three regimes:
\begin{itemize}
\item If $L/4 \le R \le 4L$, then $|\alpha_L - \alpha_v| \asymp (A/L^2)|v - L|$ and $u_v' \asymp L/A$, so the integral is comparable to $(R - L)^2 / L \asymp |\sqrt{R} - \sqrt{L}|^2$.
\item If $R \ge 4L$, then for $v \in [R/2, R]$ we have $v \ge 2L$, so $\alpha_v \le \alpha_{2L} \le \frac{3}{4} \alpha_L$ for $L_0$ sufficiently large; hence $\alpha_L - \alpha_v \gtrsim \alpha_L$, and integrating over $[R/2, R]$ yields $\int_{R/2}^R (\alpha_L - \alpha_v) u_v' \, dv \gtrsim \alpha_L R^2 / \log R \gtrsim R \asymp |\sqrt{R} - \sqrt{L}|^2$ (since $x / \log x$ is increasing for $x \ge e$ and $R \ge 4L$).
\item If $R \le L/4$, integrating backward over $[L/2, 3L/4]$ yields $\int_{L/2}^{3L/4} (\alpha_v - \alpha_L) u_v' \, dv \gtrsim L \asymp |\sqrt{R} - \sqrt{L}|^2$.
\end{itemize}
Adjusting the implicit constant depending on $L_0$ completes the proof.
\end{proof}

Notice that $Q(u_L) = 4L - e^{\alpha_L} - E_L \sim 4L$ (since $E_L = O(L/A)$ by Lemma~\ref{lem:prime-sums} below), which implies $Q(u) > 0$ for large $u$ and $Q(u) = o(u)$ as $u \to \infty$, hence $W_*(n) = n^{1 - o(1)}$.

Define $t(n) := (\log n \log_2 n)^{1/4}$ for $n \ge 3$ and $t(2) := 0$. Set $t_L := (u_L \log u_L)^{1/4}$. Direct differentiation gives $t_L' \asymp L^{-1/2}$, whence
\[
|t_R - t_L| \asymp |\sqrt{R} - \sqrt{L}| \qquad (R, L \ge L_0).
\]
Put
\begin{equation}\label{eq:DeltaL}
\Delta_L := \frac{L^{3/2}}{A}.
\end{equation}
For $u \asymp u_L$, a unit interval in the $t$-coordinate corresponds to an interval in $u$ of length at most $C \Delta_L$. Conversely, for any fixed $c > 0$ and sufficiently large $L$ (so that $u \asymp u_L$ on $|u - u_L| \le c \Delta_L$), the $t$-coordinate stays within $Cc$ of $t_L$, and by Lemma~\ref{lem:Q-concavity} the drop $2L - E_L - (Q(u) - \alpha_L u)$ is bounded by $O_c(1)$.

\subsection{Prime sums and short-interval probabilities}

For $L \ge L_0$, set $x := e^L$, and for primes $p \le x$ write $a_p := p^{-1 + \alpha_L}$.

\begin{lemma}\label{lem:prime-sums}
For $L \ge L_0$ and $x = e^L$, we have $E_L \asymp L/A$ and
\begin{equation}\label{eq:prime-sums}
\sum_{p \le x} a_p = E_L + O(1), \qquad \sum_{p \le x} a_p \log p = u_L + O(L), \qquad \sum_{p \le x} a_p (\log p)^2 \asymp \frac{L^3}{A}.
\end{equation}
Moreover, since $\alpha_L \le \alpha_{L_0} \le 1/4$, we have $\sum_{p \le x} a_p^2 (\log p)^j = O_j(1)$ for each fixed $j \ge 0$.
\end{lemma}

\begin{proof}
By \cite[Theorem~5]{RosserSchoenfeld1962}, there exists a constant $B$ such that
\[
\sum_{\log p \le v} \frac{1}{p} = \log v + B + O(v^{-2}) \qquad (v \ge 1).
\]
For $j \in \{0, 1, 2\}$, applying summation by parts expresses $\sum_{p \le x} a_p (\log p)^j$ as the main integral $\int_1^L v^{j-1} e^{\alpha_L v} \, dv$ plus an error of order
\[
O\!\left(1 + e^{\alpha_L L} L^{j-2} + \int_1^L \frac{|(v^j e^{\alpha_L v})'|}{v^2} \, dv\right).
\]
Splitting the integral at $v = L/2$ yields error $O(1)$ for $j = 0$ and $O(L)$ for $j = 1$. For $j = 2$, the derivative integral is bounded by $(2 + A) E_L = O(L)$. Finally, $E_L \asymp L/A$ and $\int_1^L v e^{\alpha_L v} \, dv \asymp L^3/A$: lower bounds follow by restricting to $[L - 1/\alpha_L, L]$, while upper bounds follow by splitting at $L/2$ and using exponential decay. When $\alpha_L \le 1/4$, each term $a_p^2 (\log p)^j$ is at most $p^{-3/2}(\log p)^j$, which is summable over all primes.
\end{proof}

We now consider two models of independent random variables $(J_p)_{p \le x}$ indexed by primes $p \le x$:
\begin{enumerate}
\item[(I)] Geometric model: $J_p \in \N_0$ with $\Prob(J_p = j) = (1 - a_p) a_p^j$ for $j \ge 0$.
\item[(II)] Bernoulli model: $J_p \in \{0, 1\}$ with $\Prob(J_p = 1) = a_p / (1 + a_p)$.
\end{enumerate}

\begin{lemma}\label{lem:berry-esseen}
In both models (I) and (II), let $S := \sum_{p \le x} J_p \log p$. Then $\E S = u_L + O(L)$ and $\Var(S) \asymp L^3/A$. Furthermore, for every $h > 0$ and every $y \in \R$,
\begin{equation}\label{eq:short-interval}
\Prob\big(S \in [y, y + h \Delta_L]\big) \lesssim \frac{h}{\sqrt{A}} + \sqrt{\frac{A}{L}},
\end{equation}
and the same upper bound remains valid if any single prime term $J_p \log p$ is omitted from $S$. In addition, for any fixed $c > 0$, there exists $L_1(c) \ge L_0$ such that for all $L \ge L_1(c)$,
\begin{equation}\label{eq:window-lower}
\Prob\big(|S - u_L| \le c \Delta_L\big) \gtrsim_c \frac{1}{\sqrt{A}}.
\end{equation}
\end{lemma}

\begin{proof}
Since $a_p$ is uniformly bounded away from $1$ for $L \ge L_0$, in both models we have $\E J_p = a_p + O(a_p^2)$, $\Var(J_p) \asymp a_p$, and $\E|J_p - \E J_p|^3 = O(a_p)$ (for model (I), $\sum_{j \ge 1} j^3 a_p^j \lesssim a_p$). By Lemma~\ref{lem:prime-sums}, $\E S = u_L + O(L)$, $\Var(S) \asymp L^3/A$, and
\[
\sum_{p \le x} \E\big|J_p \log p - \E(J_p \log p)\big|^3 \lesssim L \sum_{p \le x} a_p (\log p)^2 \lesssim L \Var(S).
\]
Omitting any single prime term leaves $\Var(S)$ of the same order $L^3/A$. By the classical Berry--Esseen inequality \cite[Chapter~III, Theorem~1, eq.~(15)]{Esseen1945} (see also \cite{Berry1941}) for independent (not necessarily identically distributed) random variables, the distribution function of $(S - \E S)/\sqrt{\Var(S)}$ differs uniformly from the standard normal distribution function by $O(\sqrt{A/L})$. Since $\Delta_L / \sqrt{\Var(S)} \asymp A^{-1/2}$, any interval of length $h \Delta_L$ receives Gaussian mass $O(h/\sqrt{A})$, giving \eqref{eq:short-interval}. Finally, for fixed $c > 0$, we have $|\E S - u_L|/\sqrt{\Var(S)} = O(\sqrt{A/L}) \to 0$, so the standardized interval corresponding to $[u_L - c\Delta_L, u_L + c\Delta_L]$ receives Gaussian mass $\asymp_c A^{-1/2}$, which dominates the Berry--Esseen error $O(\sqrt{A/L})$ for all $L \ge L_1(c)$. This yields \eqref{eq:window-lower}.
\end{proof}

\section{Sharpness of the critical weight \texorpdfstring{$W_*$}{W*} on \texorpdfstring{$\HH^2$}{H2}}\label{sec:sharpness}

In this section, we establish the feasibility of $W_*$ on $\HH^2$ via a distance-weighted divisor estimate and prove its matching sharpness.

\subsection{Distance-weighted divisor estimate and upper bound}

\begin{proposition}\label{prop:divisor}
For every integer $N \ge 2$, set $L := \max\{L_0, \log_2 N\}$. Then
\begin{equation}\label{eq:dist-divisor}
\sum_{\substack{k \mid N \\ k \ge 2}} \frac{(\log k)^2}{W_*(k)} \big(1 + |t(k) - t_L|\big)^2 \lesssim (\log N)^2.
\end{equation}
\end{proposition}

\begin{proof}
The finitely many $N$ for which $L = L_0$ may be absorbed into the implicit constant, so we assume $L = \log_2 N \ge L_0$, whence $\log N = e^L = x$. For sufficiently large $k$, writing $u = \log k$, the unweighted summand in \eqref{eq:dist-divisor} equals
\[
k^{-1 + \alpha_L} \sqrt{\log u} \exp\big(Q(u) - \alpha_L u\big).
\]
The contribution of finitely many small $k$ is $O(1 + L) = O((\log N)^2)$.

We enlarge the set of divisors of $N$ to the set $\mathcal{M}_N$ of all positive integers whose prime factors consist of arbitrary primes $p \le x$ together with the prime factors of $N$ exceeding $x$. Assign to each $k \in \mathcal{M}_N$ a probability proportional to $k^{-1+\alpha_L}$. Under this probability measure, the prime exponents of $k$ are independent, and the exponents for $p \le x$ follow model (I) of Lemma~\ref{lem:berry-esseen}. The normalization constant is the Euler product
\[
Z_N := \prod_{p \le x} (1 - a_p)^{-1} \prod_{\substack{p \mid N \\ p > x}} (1 - p^{-1+\alpha_L})^{-1}.
\]
Since $-\log(1 - a_p) = a_p + O(a_p^2)$, Lemma~\ref{lem:prime-sums} shows that the logarithm of the first product is $E_L + O(1)$. For the second product, $N$ has at most $(\log N)/\log x = e^L/L$ prime factors $p > x$, each satisfying $p^{-1+\alpha_L} \le e^{-L + \alpha_L L} = 2L e^{-L}$, so the second product is $O(1)$. Hence $Z_N \lesssim e^{E_L}$. Conditioning on the fixed contribution of the prime factors $p > x$ only shifts the interval for $\log k$, so \eqref{eq:short-interval} still gives the short-interval probability bound.

We split the sum over $k$ into two ranges. First, consider $u = u_R$ with $L/4 \le R \le 4L$. Here $\sqrt{\log u} \asymp \sqrt{A}$. Partition these integers according to the unit interval containing $t(k) - t_L$. Each unit interval corresponds to a $u$-interval of length at most $C \Delta_L$, and therefore has probability at most $C / \sqrt{A}$ by \eqref{eq:short-interval}. By Lemma~\ref{lem:Q-concavity}, on the $j$-th unit interval away from $t_L$, we have
\[
\exp\big(Q(u) - \alpha_L u\big) \le e^{2L - E_L} e^{-c j^2}.
\]
Summing $(j + 2)^2 e^{-c j^2}$ over $j \ge 0$ and multiplying by $Z_N \cdot \sqrt{A} \cdot (C/\sqrt{A}) \lesssim e^{E_L}$, we obtain a total contribution of at most $C e^{E_L} e^{2L - E_L} = C e^{2L} = C (\log N)^2$.

Second, in the remaining range ($R < L/4$ or $R > 4L$), we have $(\sqrt{R} - \sqrt{L})^2 \ge \frac{1}{5}(R + L)$, so \eqref{eq:Q-drop} yields $Q(u_R) - \alpha_L u_R \le 2L - E_L - c(R + L)$. Moreover, $t(k) = t_R \asymp \sqrt{R}$, $t_L \asymp \sqrt{L}$, and $u_R \asymp R^2 / \log(2R)$, whence $\sqrt{\log u_R}\,(1 + |t(k) - t_L|)^2 \lesssim (1 + R + L)\sqrt{\log(2R)}$. Multiplying by $e^{-c(R + L)}$ gives a uniformly bounded factor; summing $k^{-1+\alpha_L}$ over $\mathcal{M}_N$ and using $Z_N \lesssim e^{E_L}$ then bounds the total contribution from this range by $C e^{2L - E_L} Z_N \lesssim e^{2L} = (\log N)^2$. This proves \eqref{eq:dist-divisor}.
\end{proof}

\begin{theorem}\label{thm:Wstar-upper}
If a Dirichlet series $g(s) = \sum_{n=2}^{\infty} b_n n^{-s}$ satisfies $\sum_{n=2}^{\infty} |b_n|^2 W_*(n) < \infty$, then $g$ converges absolutely in $\C_0$, $T_g$ is compact on $\HH^2$, and
\[
\|T_g\|_{\HH^2 \to \HH^2} \lesssim \left(\sum_{n=2}^{\infty} |b_n|^2 W_*(n)\right)^{1/2},
\]
with an implicit constant independent of $g$. In particular, $W_*$ is feasible on $\HH^2$. The same conclusions hold for any positive weight $W$ satisfying $W(n) \gtrsim W_*(n)$ for all sufficiently large $n$.
\end{theorem}

\begin{proof}
Dropping the distance factor $(1 + |t(k) - t_L|)^2 \ge 1$ from \eqref{eq:dist-divisor} and applying the weighted Cauchy--Schwarz method of Section~\ref{sec:prelim} establishes the desired uniform norm bound for all Dirichlet polynomials (hence the feasibility of $W_*$). Since $W_*(n) = n^{1 - o(1)}$, for every $\sigma > 0$ we have $\sum_{n=2}^{\infty} n^{-2\sigma} / W_*(n) < \infty$, so the Cauchy--Schwarz inequality ensures absolute convergence of $g$ in $\C_0$. Approximating $g$ in operator norm by its Dirichlet polynomial truncations yields both the compactness of $T_g$ and the norm bound for $g$.
\end{proof}

\subsection{Matching lower bound and sharpness}

We next construct square-free integers near the tangency point $u_L$ and matched test polynomials to prove that $W_*$ cannot be improved uniformly.

\begin{lemma}\label{lem:square-free}
For any fixed small constant $c > 0$ and any sufficiently large $L \ge L_1(c)$, set $x := e^L$, and for each prime $p \le x$ put $q_p := \lceil \sqrt{x/p} \rceil$. Then there exists a finite set $K$ of square-free integers composed of primes $p \le x$ such that:
\begin{enumerate}
\item[(i)] $|\log k - u_L| \le c \Delta_L$ for every $k \in K$;
\item[(ii)] $\sum_{p \mid k} q_p^{-2} \lesssim 1$ uniformly for $k \in K$;
\item[(iii)] $\sum_{k \in K} W_*(k)^{-1} \asymp x^2 / u_L^2$,
where the implicit constants in (ii) and (iii) may depend on $c$.
\end{enumerate}
\end{lemma}

\begin{proof}
Consider the Bernoulli model (II) of Lemma~\ref{lem:berry-esseen}, where each prime $p \le x$ is included independently with probability $a_p/(1 + a_p)$. The random product $k = \prod_{p \le x} p^{J_p}$ is square-free and has probability $Z_L^{-1} k^{-1+\alpha_L}$, with normalization constant $Z_L := \prod_{p \le x} (1 + a_p) \asymp e^{E_L}$ by Lemma~\ref{lem:prime-sums}. Let $\mathcal{W}$ be the window event $\{|\log k - u_L| \le c \Delta_L\}$. By \eqref{eq:window-lower}, $\Prob(\mathcal{W}) \ge c' / \sqrt{A}$.

Conditioned on $p \mid k$, the event $\mathcal{W}$ restricts the log-sum of the remaining primes to a shifted interval of length $2c\Delta_L$, so \eqref{eq:short-interval} gives $\Prob(\mathcal{W} \mid p \mid k) \le C / \sqrt{A}$. Hence $\Prob(\mathcal{W} \cap \{p \mid k\}) \le C a_p / \sqrt{A}$. Since $q_p \ge \sqrt{x/p}$, $x^{\alpha_L} = 2L$, and $\pi(x) \lesssim x / \log x$, we have
\[
\sum_{p \le x} \frac{a_p}{q_p^2} \le x^{-1} \sum_{p \le x} p^{\alpha_L} \le x^{\alpha_L - 1} \pi(x) = O(1).
\]
Multiplying by $q_p^{-2}$, summing over $p \le x$, and dividing by $\Prob(\mathcal{W}) \ge c'/\sqrt{A}$, we deduce that $\E\big[\sum_{p \mid k} q_p^{-2} \mid \mathcal{W}\big] = O(1)$. By Markov's inequality, discarding those $k$ for which $\sum_{p \mid k} q_p^{-2}$ exceeds a suitable fixed constant leaves a subset $K \subset \mathcal{W}$ with $\Prob(K) \asymp A^{-1/2}$ (the upper bound follows from \eqref{eq:short-interval}).

For every $k \in K$, we have $\log k \asymp u_L$, $\sqrt{\log_2 k} \asymp \sqrt{A}$, and $Q(\log k) - \alpha_L \log k = 2L - E_L + O(1)$. Therefore,
\[
\sum_{k \in K} \frac{1}{W_*(k)} = \sum_{k \in K} k^{-1+\alpha_L} \frac{\sqrt{\log_2 k}}{(\log k)^2} \exp\big(Q(\log k) - \alpha_L \log k\big) \asymp Z_L \Prob(K) \frac{\sqrt{A}}{u_L^2} e^{2L - E_L} \asymp \frac{x^2}{u_L^2},
\]
which proves (iii).
\end{proof}

\begin{lemma}\label{lem:test-poly}
Fix a small constant $c > 0$ as in Lemma~\ref{lem:square-free}, let $L \ge L_1(c)$ be sufficiently large, and let $x = e^L$, $q_p = \lceil \sqrt{x/p} \rceil$, and $K$ be given by Lemma~\ref{lem:square-free}. Define the Dirichlet polynomials
\[
f_L(s) := \prod_{p \le x} \left(\sum_{j=0}^{q_p} \sin\!\left(\frac{(j+1)\pi}{q_p + 2}\right) p^{-js}\right), \qquad g_L(s) := \sum_{k \in K} W_*(k)^{-1} k^{-s}.
\]
Then for every integer $j \ge 1$ with $\log j \le x$, the shifted test polynomial $f_{L,j}(s) := j^{-s} f_L(s)$ satisfies
\begin{equation}\label{eq:test-lower}
\frac{\langle T_{g_L} f_{L,j}, f_{L,j} \rangle_{\HH^2}}{\|f_{L,j}\|_{\HH^2}^2} \gtrsim \left(\sum_{k \in K} W_*(k)^{-1}\right)^{1/2}.
\end{equation}
\end{lemma}

\begin{proof}
If $n^{-s}$ appears in $f_L$, then $\log n \le \sum_{p \le x} q_p \log p \lesssim x$: indeed, $q_p \le 1 + \sqrt{x/p}$, and summation by parts from $\sum_{p \le y} \log p \lesssim y$ gives $\sum_{p \le x} (\log p)/\sqrt{p} \lesssim \sqrt{x}$.

For a fixed prime $p \le x$, put $c_j := \sin\big(\frac{(j+1)\pi}{q_p + 2}\big)$ for $0 \le j \le q_p$, with $c_{-1} = c_{q_p+1} = 0$. The trigonometric identity $c_{j-1} + c_{j+1} = 2 \cos\big(\frac{\pi}{q_p+2}\big) c_j$ yields
\[
\frac{\sum_{j=0}^{q_p - 1} c_j c_{j+1}}{\sum_{j=0}^{q_p} c_j^2} = \cos\!\left(\frac{\pi}{q_p + 2}\right).
\]
By the product structure of $f_L$ and the fact that each $k \in K$ is square-free,
\[
\frac{\langle k^{-s} f_{L,j}, f_{L,j} \rangle_{\HH^2}}{\|f_{L,j}\|_{\HH^2}^2} = \frac{\langle k^{-s} f_L, f_L \rangle_{\HH^2}}{\|f_L\|_{\HH^2}^2} = \prod_{p \mid k} \cos\!\left(\frac{\pi}{q_p + 2}\right) \gtrsim 1,
\]
where the last step uses $-\log \cos\big(\frac{\pi}{q+2}\big) \lesssim q^{-2}$ ($q \ge 1$) together with Lemma~\ref{lem:square-free}(ii).

Since both $g_L$ and $f_{L,j}$ have nonnegative coefficients, every nonzero term in $\langle T_{g_L} f_{L,j}, f_{L,j} \rangle_{\HH^2}$ comes from indices $N$ in the support of $f_{L,j}$, for which $\log N \le C x + \log j \le (C + 1) x$. Using \eqref{eq:coeff-formula}, $\log k \asymp u_L$ for $k \in K$, and Lemma~\ref{lem:square-free}(iii), we obtain
\[
\frac{\langle T_{g_L} f_{L,j}, f_{L,j} \rangle_{\HH^2}}{\|f_{L,j}\|_{\HH^2}^2} \gtrsim \frac{u_L}{x} \sum_{k \in K} W_*(k)^{-1} \asymp \left(\sum_{k \in K} W_*(k)^{-1}\right)^{1/2}. \qedhere
\]
\end{proof}

\begin{theorem}\label{thm:Wstar-lower}
Let $W$ be a positive weight on $\{n \in \N : n \ge 2\}$ such that $W(n)/W_*(n) \to 0$ as $n \to \infty$. Then:
\begin{enumerate}
\item[(i)] $W$ is not feasible on $\HH^2$; that is, the uniform estimate \eqref{eq:uniform-est} with $p = 2$ fails for Dirichlet polynomials.
\item[(ii)] There exists a Dirichlet series $g(s) = \sum_{n=2}^{\infty} b_n n^{-s}$, converging absolutely in $\C_0$, such that $\sum_{n=2}^{\infty} |b_n|^2 W(n) < \infty$ while $T_g$ is unbounded on $\HH^2$.
\end{enumerate}
\end{theorem}

\begin{proof}
(i) Fix a small constant $c > 0$ as in Lemma~\ref{lem:square-free}, take $L \ge L_1(c)$ sufficiently large, let $K$ and $g_L$ be given by Lemmas~\ref{lem:square-free} and~\ref{lem:test-poly}, and set $\varepsilon_L := \max_{k \in K} W(k)/W_*(k)$. Since $\min K \to \infty$ as $L \to \infty$, we have $\varepsilon_L \to 0$. Moreover,
\[
\sum_{k \in K} |[g_L]_k|^2 W(k) \le \varepsilon_L \sum_{k \in K} W_*(k)^{-1},
\]
so \eqref{eq:test-lower} (with $j = 1$) gives $\|T_{g_L}\| / \big(\sum |[g_L]_k|^2 W(k)\big)^{1/2} \gtrsim \varepsilon_L^{-1/2} \to \infty$. Thus \eqref{eq:uniform-est} fails.

(ii) Replace $W$ by $\widetilde{W}(n) := \max\{W(n), W_*(n)/\log_2 n\}$ (assigned positive values on small indices). Then $\widetilde{W}(n)/W_*(n) \to 0$ and $\widetilde{W}(n) \ge n^{1 - o(1)}$. Using the explicit nonnegative-coefficient polynomials $g_L$ and test polynomials $f_L$ from the proof of part (i) (Lemmas~\ref{lem:square-free} and~\ref{lem:test-poly}), since $\min K \to \infty$ and the normalized test inner product tends to $+\infty$ as $L \to \infty$, we may recursively choose parameters $L_j \to \infty$ so that the corresponding supports $K_j$ satisfy $\min K_j > \max \bigcup_{i < j} K_i$ and the $\widetilde{W}$-normalized polynomials $g_j := g_{L_j} / \big(\sum_{k \in K_j} |[g_{L_j}]_k|^2 \widetilde{W}(k)\big)^{1/2}$ satisfy $\langle T_{g_j} f_{L_j}, f_{L_j} \rangle_{\HH^2} / \|f_{L_j}\|_{\HH^2}^2 \ge 4^j$. Set $g := \sum_{j=1}^{\infty} 2^{-j} g_j$. Because the supports are pairwise disjoint,
\[
\sum_{n=2}^{\infty} |b_n|^2 W(n) \le \sum_{n=2}^{\infty} |b_n|^2 \widetilde{W}(n) = \sum_{j=1}^{\infty} 4^{-j} < \infty.
\]
For every $\sigma > 0$, $\sum_{n=2}^{\infty} n^{-2\sigma}/\widetilde{W}(n) < \infty$, so the Cauchy--Schwarz inequality guarantees that $g$ converges absolutely in $\C_0$. Since all coefficients of $g$ and of the test polynomials are nonnegative, the $j$-th test vector yields a normalized inner product for $T_g$ of at least $2^{-j} \cdot 4^j = 2^j$. Hence $T_g$ is unbounded on $\HH^2$.
\end{proof}

\begin{remark}\label{rem:pointwise}
If arbitrary pointwise reductions of a weight are allowed, then no single feasible weight can be dominated up to a multiplicative constant by every feasible weight. Indeed, any feasible weight $W$ must satisfy $\limsup_{n \to \infty} W(n) = \infty$ (otherwise $W/W_* \to 0$). Choosing a strictly increasing sequence $(n_j)_{j \ge 1}$ with $W(n_j) \ge j^4$ and replacing $W(n_j)$ by $j^2$ while keeping $W$ unchanged elsewhere yields a new weight $W'$. Splitting any polynomial $g$ into its part on $\{n_j\}$ and its complement, the complement is controlled by $W$, while on $\{n_j\}$ we have by \eqref{eq:monomial-norm} and the Cauchy--Schwarz inequality
\[
\left\|\sum_j b_{n_j} T_{n_j^{-s}}\right\| \le \sum_j |b_{n_j}| \le \left(\sum_j j^2 |b_{n_j}|^2\right)^{1/2} \left(\sum_j j^{-2}\right)^{1/2}.
\]
Hence $W'$ is still feasible, whereas $W(n_j)/W'(n_j) \ge j^2 \to \infty$. Thus the optimality in Theorem~\ref{thm:Wstar-lower} pertains specifically to uniform reduction across all sufficiently large indices.
\end{remark}

\section{Asymptotic expansion and explicit critical thresholds}\label{sec:asymptotics}

In this section, we compute the asymptotic expansion of $Q(\log n)^2 / (4\log n)$ and deduce the exact feasibility thresholds for the exponential and power-factor weight families.

\begin{proposition}\label{prop:Q-expansion}
As $n \to \infty$,
\begin{equation}\label{eq:Q-expansion}
\begin{split}
\frac{Q(\log n)^2}{4 \log n} &= \log_2 n + \log_3 n - 2 + \frac{\log_3 n - 3}{\log_2 n} \\
&\quad + \frac{-\frac{1}{2}(\log_3 n)^2 + 4\log_3 n - 12}{(\log_2 n)^2} + O\!\left(\frac{(\log_3 n)^3}{(\log_2 n)^3}\right).
\end{split}
\end{equation}
\end{proposition}

\begin{proof}
In the integral defining $E_L$, make the substitution $w = L - v$ and split at $v = L/2$. On $1 \le v \le L/2$, the integral is $O(\sqrt{L} \log L)$. On $0 \le w \le L/2$, expand
\[
\frac{1}{L - w} = \frac{1}{L} + \frac{w}{L^2} + \frac{w^2}{L^3} + O\!\left(\frac{w^3}{L^4}\right).
\]
For each $j \in \{0,1,2\}$, substituting $w = L/2 + Ls/A$ (with $\alpha_L = A/L$) shows that extending $\int_0^{L/2} w^j e^{-\alpha_L w}\,dw$ to $w \in [0, \infty)$ incurs an error of order $O_j(L^{j+1} e^{-A/2}/A)$; multiplying by the corresponding factor $2L \cdot L^{-(j+1)}$ gives an error of $O_j(L e^{-A/2}/A)$ for each term, and hence a total extension error of $O(L e^{-A/2}/A) = O(L A^{-4})$ for $E_L$ (exponentially small in $A$ relative to $L$), while the Taylor remainder contributes $2L \cdot O(L^{-4}) \int_0^{L/2} w^3 e^{-\alpha_L w} \, dw = O(L A^{-4})$. Using $\int_0^\infty w^j e^{-\alpha_L w} \, dw = j! \, \alpha_L^{-j-1}$ therefore yields
\[
E_L = 2L \left(\frac{1}{A} + \frac{1}{A^2} + \frac{2}{A^3} + O(A^{-4})\right).
\]
By \eqref{eq:Q-intro} and $\alpha_L u_L = 2L - e^{\alpha_L}$, we obtain
\begin{equation}\label{eq:Q-in-A}
\frac{Q(u_L)^2}{4 u_L} = 2A \left(1 - \frac{E_L}{4L}\right)^2 + O\!\left(\frac{A}{L}\right) = 2A - 2 - \frac{3}{2A} - \frac{3}{A^2} + O(A^{-3}).
\end{equation}
Taking logarithms in $u_L = \log n$ and using $u_L = (2L^2/A)(1 + O(1/L))$ yields
\[
2A - \log(2A) = \log_2 n + O(1/L).
\]
Writing $z := \log_2 n$ for brevity, we invert this relation iteratively via $2A = z + \log z + \log\big(1 + (2A - z)/z\big) + O(1/L)$ and $\log(1 + y) = y - y^2/2 + O(y^3)$. Starting from $2A - z = \log z + O((\log z)/z)$, a first substitution gives $2A - z = \log z + (\log z)/z + O((\log z)^2/z^2)$, and substituting this once more into the second-order Taylor expansion of $\log\big(1 + (2A - z)/z\big)$ yields
\[
2A = z + \log z + \frac{\log z}{z} + \frac{\log z - \frac{1}{2}(\log z)^2}{z^2} + O\!\left(\frac{(\log z)^3}{z^3}\right).
\]
Inserting this expansion into \eqref{eq:Q-in-A} establishes \eqref{eq:Q-expansion}.
\end{proof}

\begin{theorem}\label{thm:thresholds}
For sufficiently large $n$, let $u := \log n$ and $z := \log_2 n$.
\begin{enumerate}
\item[(a)] The weight $W_c(n) = n \exp(-c\sqrt{u z})$ is feasible on $\HH^2$ if and only if $c \le 2$.
\item[(b)] The weight $W_\beta(n) = n \exp\big(-2\sqrt{u(z + \log z + \beta)}\big)$ is feasible on $\HH^2$ if and only if $\beta \le -2$.
\item[(c)] The weight $W_\eta(n) = n \exp\big(-2\sqrt{u(z + \log z - 2 + (\log z + \eta)/z)}\big)$ is feasible on $\HH^2$ if and only if $\eta < -3$.
\item[(d)] The weight $W_{a,b}(n) = n (\log n)^a (\log_2 n)^{-b} e^{-Q(\log n)}$ is feasible on $\HH^2$ if and only if $a > 2$, or $a = 2$ and $b \le 1/2$.
\end{enumerate}
In every feasible case, finite weighted norm $\sum_{n \ge 2} |b_n|^2 W(n) < \infty$ ensures absolute convergence of $g$ in $\C_0$ and compactness of $T_g$ on $\HH^2$. In every non-feasible case, there exists a single symbol $g$ converging absolutely in $\C_0$ with finite $W$-weighted norm such that $T_g$ is unbounded on $\HH^2$. Moreover, as $n \to \infty$,
\[
\frac{W_*(n)}{W_{c=2}(n)} \to 0, \qquad \frac{W_*(n)}{W_{\beta=-2}(n)} \to 0, \qquad \frac{W_*(n)}{W_\eta(n)} \to 0 \quad (\eta < -3).
\]
\end{theorem}

\begin{proof}
For any weight of the form $W(n) = n \exp\big(-2\sqrt{u H(n)}\big)$ with $H(n) \sim z$, comparing $\log(W(n)/W_*(n))$ via $\sqrt{H} - \sqrt{Q^2/(4u)} = (H - Q^2/(4u)) / (\sqrt{H} + \sqrt{Q^2/(4u)})$ yields
\[
\log \frac{W(n)}{W_*(n)} = -\big(1 + o(1)\big)\sqrt{\frac{u}{z}} \left(H(n) - \frac{Q(u)^2}{4u}\right) + O(z).
\]
In each finite-order comparison below, the leading nonzero term of $H(n) - Q(u)^2/(4u)$, once multiplied by $\sqrt{u/z}$, dominates $O(z)$, so the asymptotic behavior of $W(n)/W_*(n)$ is determined by the sign of this leading difference: when it is negative, $W(n)/W_*(n) \to \infty$ and $W$ is feasible by Theorem~\ref{thm:Wstar-upper}; when it is positive, $W(n)/W_*(n) \to 0$ and $W$ fails by Theorem~\ref{thm:Wstar-lower}.

For (a), when $c \le 0$ we have $W_c(n) \ge n \ge W_*(n)$ for all sufficiently large $n$. For $c > 0$ with $c \ne 2$, $H(n) = (c^2/4) z$ does not satisfy $H(n) \sim z$, so we compare directly via
\[
\log \frac{W_c(n)}{W_*(n)} = Q(u) - c\sqrt{uz} - 2z + \frac{1}{2}\log z.
\]
By \eqref{eq:Q-expansion} and $Q(u) > 0$ for sufficiently large $u$, we have $Q(u)/\sqrt{uz} \to 2$. Since $z = o(\sqrt{uz})$, the right-hand side tends to $+\infty$ when $c < 2$ (so $W_c$ is feasible by Theorem~\ref{thm:Wstar-upper}) and to $-\infty$ when $c > 2$ (so $W_c$ fails by Theorem~\ref{thm:Wstar-lower}). At $c = 2$, $H(n) = z$ satisfies $H(n) \sim z$, and comparing with \eqref{eq:Q-expansion} gives leading difference $-\log z < 0$, so $W_{c=2}(n)/W_*(n) \to \infty$ and $W_{c=2}$ is feasible.

For (b), $H(n) = z + \log z + \beta$. Comparing with \eqref{eq:Q-expansion}, $H(n) < Q(u)^2/(4u)$ for $\beta < -2$ and also at $\beta = -2$ (since $(\log z - 3)/z > 0$), whereas $H(n) > Q(u)^2/(4u)$ for $\beta > -2$.

For (c), $H(n) = z + \log z - 2 + (\log z + \eta)/z$. For $\eta < -3$, $H(n) < Q(u)^2/(4u)$; for $\eta > -3$, $H(n) > Q(u)^2/(4u)$. At the endpoint $\eta = -3$, the next term in \eqref{eq:Q-expansion} is negative (with leading part $-\frac{1}{2}(\log z)^2/z^2$), so $H(n) > Q(u)^2/(4u)$ and $W_{\eta=-3}(n)/W_*(n) \to 0$, whence the endpoint fails.

For (d), $W_{a,b}(n) / W_*(n) = (\log n)^{a-2} (\log_2 n)^{1/2 - b}$, which is bounded away from $0$ if and only if $a > 2$, or $a = 2$ and $b \le 1/2$, and tends to $0$ otherwise. Applying Theorems~\ref{thm:Wstar-upper} and~\ref{thm:Wstar-lower} completes the proof.
\end{proof}

\begin{remark}\label{rem:variants}
The same comparison with \eqref{eq:Q-expansion} immediately classifies other variations:
\begin{enumerate}
\item[(i)] For $H(n) = z + \lambda \log z + \beta$, feasibility holds for $\lambda < 1$, fails for $\lambda > 1$, and reduces to $\beta \le -2$ when $\lambda = 1$. When $\lambda = 1$ and a term $\gamma \log_4 n$ is inserted after $\log z$ (so $H(n) = z + \log z + \gamma \log\log z + \beta$), feasibility holds for $\gamma < 0$, fails for $\gamma > 0$, and reduces to $\beta \le -2$ when $\gamma = 0$. Similarly, for $H(n) = z + \log z - 2 + (\lambda \log z + \eta)/z$, feasibility holds for $\lambda < 1$, fails for $\lambda > 1$, and reduces to $\eta < -3$ when $\lambda = 1$.
\item[(ii)] If the outer factor $-c$ is retained in $n \exp(-c\sqrt{u(z + \lambda \log z + \beta)})$, the lower-order terms affect only the critical case $c = 2$; for example, adding $u \log z$ inside the square root yields feasibility if and only if $c < 2$ (since at $c = 2$ one has $\beta = 0 > -2$). By contrast, replacing $uz$ by $uz(1 + \log z)$ multiplies the radical by $\sqrt{1 + \log z}$, so every fixed $c > 0$ fails while $c \le 0$ holds.
\end{enumerate}
\end{remark}

\section{The common critical weight on \texorpdfstring{$\HH^p$}{Hp} for \texorpdfstring{$0 < p < \infty$}{0 < p < infty}}\label{sec:Hp}

In this section, we prove that the critical weight $W_*$ of \eqref{eq:Wstar-intro} is in fact the common sharp critical weight on $\HH^p$ for every $0 < p < \infty$, and we develop the distance-weighted harmonic Carleson and analytic-power transfer tools that will also drive the block-wise and matrix theories in Sections~\ref{sec:blocks} and~\ref{sec:matrix}.

\begin{theorem}\label{thm:Hp-common}
Let $0 < p < \infty$.
\begin{enumerate}
\item[(i)] There exists a constant $C_p > 0$ such that whenever a Dirichlet series $g(s) = \sum_{n=2}^{\infty} b_n n^{-s}$ satisfies $\sum_{n=2}^{\infty} |b_n|^2 W_*(n) < \infty$, the series $g$ converges absolutely in $\C_0$, $T_g$ is compact on $\HH^p$, and
\begin{equation}\label{eq:Hp-upper}
\|T_g\|_{\HH^p \to \HH^p} \le C_p \left(\sum_{n=2}^{\infty} |b_n|^2 W_*(n)\right)^{1/2}.
\end{equation}
In particular, $W_*$ is feasible on $\HH^p$.
\item[(ii)] Conversely, if $W$ is a positive weight on $\{n \in \N : n \ge 2\}$ such that $W(n)/W_*(n) \to 0$ as $n \to \infty$, then $W$ is not feasible on $\HH^p$. Moreover, there exists a single Dirichlet series $g(s) = \sum_{n=2}^{\infty} b_n n^{-s}$, converging absolutely in $\C_0$ with $\sum_{n=2}^{\infty} |b_n|^2 W(n) < \infty$, such that $T_g$ is unbounded on $\HH^p$ simultaneously for every $0 < p < \infty$.
\end{enumerate}
\end{theorem}

Combining Theorem~\ref{thm:Hp-common} with the proof of Theorem~\ref{thm:thresholds} immediately extends all explicit threshold results to every finite Hardy exponent.

\begin{corollary}\label{cor:Hp-thresholds}
For every $0 < p < \infty$, the four feasibility criteria (a)--(d) in Theorem~\ref{thm:thresholds}, together with the compactness and single unbounded symbol statements, hold on $\HH^p$.
\end{corollary}

\subsection{Distance-weighted harmonic Carleson estimates}

Recall that via multiplicative characters, every positive rational number $a/b$ (with $\gcd(a, b) = 1$) corresponds to a Fourier character $\chi(a/b) := \chi(a)\overline{\chi(b)}$ on $\T^\infty$. For $\rho \ge 0$, the multiplicative Poisson operator $P_\rho$ on $L^2(\T^\infty, m_\infty)$ acts on the Fourier mode $a/b$ with multiplier $(ab)^{-\rho}$ (with $P_0 := \mathrm{Id}$), i.e., as the product of one-variable Poisson kernels of radius $q^{-\rho}$ in each prime coordinate $q$; it is a contraction on $L^2(\T^\infty, m_\infty)$ satisfying the semigroup property $P_\sigma P_\rho = P_{\sigma + \rho}$. Throughout this section and the next, $\|\cdot\|_2$ and $\langle \cdot, \cdot \rangle$ denote the norm and inner product in $L^2(\T^\infty, m_\infty)$, and we recall the unit-scale block masses
\[
B_m(g) := \sum_{n \in I_m} |b_n|^2 W_*(n) \qquad (m \ge 0),
\]
where $I_0 := \{2\} \cup \{n \ge 3 : 0 \le t(n) < 1\}$ and $I_m := \{n \ge 3 : m \le t(n) < m + 1\}$ for $m \ge 1$.

We begin with a distance-weighted shifted tangent estimate.

\begin{lemma}\label{lem:shifted-tangent}
Fix an absolute constant $C \ge 1$. Then for all $L \ge L_0$ and all $v \ge 0$, setting $u := \log d + v$ and writing $u = u_R$ for $u \ge u_{L_0}$, we have
\begin{equation}\label{eq:shifted-tangent}
\sum_{\substack{P^+(d) \le C e^L \\ u \ge u_{L_0}}} d^{-1 + \alpha_L} \sqrt{\log u} \exp\big(Q(u) - \alpha_L u\big) \big(1 + |t_R - t_L|\big)^2 \lesssim e^{2L},
\end{equation}
where $P^+(d)$ denotes the largest prime factor of $d$ (with $P^+(1) := 1$), and the implicit constant may depend on $C$ but is independent of $v$ and $L$.
\end{lemma}

\begin{proof}
For all primes $q \le C x$ ($x = e^L$), set $a_q := q^{-1 + \alpha_L}$, and extend model (I) of Lemma~\ref{lem:berry-esseen} to $q \le C x$ by taking independent geometric variables $J_q$ with $\Prob(J_q = j) = (1 - a_q) a_q^j$. The random product $d = \prod_{q \le C x} q^{J_q}$ has distribution $\Prob(d) = Z_L^{-1} d^{-1+\alpha_L}$, where $Z_L := \prod_{q \le C x} (1 - a_q)^{-1} \asymp e^{E_L}$ by Lemma~\ref{lem:prime-sums} and the estimate $\sum_{x < q \le C x} a_q \le x^{-1+\alpha_L} \pi(Cx) \lesssim_C 1$. Conditioning on the variables for $x < q \le C x$ only shifts the interval for $\log d$, so \eqref{eq:short-interval} gives $\Prob(\log d + v \in [y, y + h \Delta_L]) \lesssim h A^{-1/2} + \sqrt{A/L}$ uniformly in $y \in \R$ and $v \ge 0$ (which simplifies to $O(A^{-1/2})$ for $h = O(1)$).

For $L/4 \le R \le 4L$, partition the range into unit intervals $j \le |t_R - t_L| < j + 1$ ($j \ge 0$). Since $u_R' \asymp L/A$ and $t_R' \asymp L^{-1/2}$, each unit interval in $t_R - t_L$ corresponds to a $u$-interval of length $O(\Delta_L)$, and therefore has probability $O(A^{-1/2})$, which cancels $\sqrt{\log u} = O(\sqrt{A})$. By Lemma~\ref{lem:Q-concavity}, $\exp(Q(u) - \alpha_L u) \le e^{2L - E_L - c j^2}$ on the $j$-th interval. Summing $(j + 2)^2 e^{-c j^2}$ over $j \ge 0$ and multiplying by $Z_L \asymp e^{E_L}$ yields $O(e^{2L})$.

In the remaining range ($R < L/4$ or $R > 4L$), we have $(\sqrt{R} - \sqrt{L})^2 \ge \frac{1}{5}(R + L)$, so \eqref{eq:Q-drop} gives $Q(u_R) - \alpha_L u_R \le 2L - E_L - c(R + L)$. Since $t_R \asymp \sqrt{R}$, $t_L \asymp \sqrt{L}$, and $u_R \asymp R^2 / \log(2R)$, the factor $\sqrt{\log u_R}\,(1 + |t_R - t_L|)^2 \lesssim (1 + R + L)\sqrt{\log(2R)}$ is absorbed uniformly by $e^{-c(R + L)}$. Using total probability at most $1$ and $Z_L \asymp e^{E_L}$ again yields $O(e^{2L})$.
\end{proof}

The next lemma is the key unit-norm tensorization estimate on large prime coordinates.

\begin{lemma}\label{lem:unit-tensor}
\begin{enumerate}
\item[(i)] Let $0 < r, a < 1$ satisfy $a \le (1 - r^2)/5$. Then for all $x, y \in \ell^2(\Z)$,
\begin{equation}\label{eq:one-coord}
\sum_{m=0}^{\infty} a^m \left|\sum_{j \in \Z} r^{|j|} x_j \overline{y_{j+m}}\right|^2 \le \|x\|_{\ell^2}^2 \|y\|_{\ell^2}^2.
\end{equation}
\item[(ii)] Let $\mathcal{P}$ be a finite set of primes such that each $q \in \mathcal{P}$ carries parameters $0 < r_q, a_q < 1$ satisfying $a_q \le (1 - r_q^2)/5$. Then for all $X, Y \in \ell^2(\Z^{\mathcal{P}})$,
\begin{equation}\label{eq:multi-coord}
\sum_{\mathbf{m} \in \N_0^{\mathcal{P}}} \left(\prod_{q \in \mathcal{P}} a_q^{m_q}\right) \left|\sum_{\mathbf{j} \in \Z^{\mathcal{P}}} \left(\prod_{q \in \mathcal{P}} r_q^{|j_q|}\right) X_{\mathbf{j}} \overline{Y_{\mathbf{j} + \mathbf{m}}}\right|^2 \le \|X\|_{\ell^2}^2 \|Y\|_{\ell^2}^2.
\end{equation}
\end{enumerate}
\end{lemma}

\begin{proof}
(i) By homogeneity, assume $\|x\|_{\ell^2} = \|y\|_{\ell^2} = 1$, and set $U := 1 - |x_0|^2$, $V := 1 - |y_0|^2$, and $c_m := \sum_{j \in \Z} r^{|j|} x_j \overline{y_{j+m}}$. For $m = 0$, applying the Cauchy--Schwarz inequality with the factor $r^{|j|}$ attached to $x_j$ gives
\[
|c_0|^2 \le \left(|x_0|^2 + r^2 \sum_{j \ne 0} |x_j|^2\right) \|y\|_{\ell^2}^2 = 1 - (1 - r^2) U.
\]
By symmetry, $|c_0|^2 \le 1 - (1 - r^2) V$, and averaging yields $|c_0|^2 \le 1 - \frac{1}{2}(1 - r^2)(U + V)$. For every $m \ge 1$, the Cauchy--Schwarz inequality gives
\[
|c_m| \le |x_0| |y_m| + \left(\sum_{j \ne 0} |x_j|^2\right)^{1/2} \left(\sum_{j \ne 0} r^{2|j|} |y_{j+m}|^2\right)^{1/2} \le \sqrt{V} + \sqrt{U},
\]
since $|y_m|^2 \le V$. Hence $\sum_{m=1}^{\infty} a^m |c_m|^2 \le \frac{2a}{1 - a}(U + V)$. Because $a \le (1 - r^2)/5 < 1/5$, we have $\frac{2a}{1 - a} \le \frac{1}{2}(1 - r^2)$. Adding the $m = 0$ and $m \ge 1$ bounds yields \eqref{eq:one-coord}.

(ii) By the triangle inequality and $\ell^2$ duality, \eqref{eq:multi-coord} follows from (and for nonnegative $X, Y$ is equivalent to) proving that for all $X, Y \in \ell^2(\Z^{\mathcal{P}})$ and $Z \in \ell^2(\N_0^{\mathcal{P}})$,
\[
\sum_{\mathbf{j}, \mathbf{m}} \left(\prod_{q \in \mathcal{P}} a_q^{m_q / 2} r_q^{|j_q|}\right) |X_{\mathbf{j}}| |Y_{\mathbf{j} + \mathbf{m}}| |Z_{\mathbf{m}}| \le \|X\|_{\ell^2} \|Y\|_{\ell^2} \|Z\|_{\ell^2}.
\]
Fixing all coordinates other than a single prime $q_0 \in \mathcal{P}$ and applying \eqref{eq:one-coord} to $|x|, |y|$ (via $\ell^2$ duality) in the $q_0$-coordinate replaces $X, Y, Z$ by their $\ell^2$-slice norms in $q_0$, reducing the trilinear sum to the same form on $\mathcal{P} \setminus \{q_0\}$ with constant $1$. Repeating this step coordinate by coordinate establishes \eqref{eq:multi-coord}.
\end{proof}

Combining Lemmas~\ref{lem:shifted-tangent} and~\ref{lem:unit-tensor} yields the fixed-scale estimate for $P_{e^{-L}}$ controlled directly by the supremum of the unit-scale block masses.

\begin{lemma}\label{lem:fixed-scale}
For every $L \ge L_0$, every $\sigma \ge 0$, every Dirichlet polynomial $g(s) = \sum_{k \ge 2} b_k k^{-s}$, and every $F \in L^2(\T^\infty, m_\infty)$,
\begin{equation}\label{eq:fixed-scale}
\|g'_\cdot(\sigma) P_{e^{-L}} F\|_2 \lesssim e^L 2^{-\sigma} \Big(\sup_{m \ge 0} B_m(g)\Big)^{1/2} \|F\|_2.
\end{equation}
\end{lemma}

\begin{proof}
Set $\rho := e^{-L}$, $r_q := q^{-\rho}$, and $a_q := q^{-1 + \alpha_L}$. For $q \ge C e^L$ (with $\alpha_L \le 1/4$), we have
\[
a_q \le (C e^L)^{-1 + \alpha_L} \le 2 L e^{-L} C^{-3/4}, \qquad 1 - r_q^2 \ge 1 - \exp(-2 L e^{-L}) \ge L e^{-L}.
\]
Fixing a sufficiently large absolute constant $C \ge 1$, we obtain $a_q \le (1 - r_q^2)/5$ for all primes $q > C e^L$, uniformly in $L \ge L_0$.

Take trigonometric polynomials $F, H \in L^2(\T^\infty, m_\infty)$ depending on finitely many primes. Split every integer $k \ge 2$ uniquely as $k = dh$, where $P^+(d) \le C e^L$ and all prime factors of $h$ exceed $C e^L$. Denote the multi-indices of Fourier modes on primes $\le C e^L$ by $\mathbf{i}$ and on primes $> C e^L$ by $\mathbf{j}$, and let $\boldsymbol{\delta}, \boldsymbol{\epsilon}$ be the prime-exponent vectors of $d$ and $h$. Put
\[
X_{\mathbf{j}} := \left(\sum_{\mathbf{i}} |\widehat{F}(\mathbf{i}, \mathbf{j})|^2\right)^{1/2}, \qquad Y_{\mathbf{j}} := \left(\sum_{\mathbf{i}} |\widehat{H}(\mathbf{i}, \mathbf{j})|^2\right)^{1/2}.
\]
By Parseval's identity, $\|X\|_{\ell^2} = \|F\|_2$ and $\|Y\|_{\ell^2} = \|H\|_2$. Using the shift formula for Fourier coefficients, the Cauchy--Schwarz inequality in $\mathbf{i}$, and $r_q^{|i_q|} \le 1$, we obtain
\[
\big|\langle \chi(k) P_\rho F, H \rangle\big| \le \sum_{\mathbf{j}} \left(\prod_{q > C e^L} r_q^{|j_q|}\right) X_{\mathbf{j}} Y_{\mathbf{j} + \boldsymbol{\epsilon}} =: D(h),
\]
which is independent of $d$. Applying Lemma~\ref{lem:unit-tensor}(ii) to the finite set of active primes $q > C e^L$ on which $F$ or $H$ depends (noting that $D(h) = 0$ if $h$ has any prime factor outside this set) yields
\begin{equation}\label{eq:h-sum}
\sum_{P^-(h) > C e^L} h^{-1 + \alpha_L} D(h)^2 \le \|F\|_2^2 \|H\|_2^2,
\end{equation}
where $P^-(h) > C e^L$ includes $h = 1$ (corresponding to $\boldsymbol{\epsilon} = \mathbf{0}$).

For $\log k \ge u_{L_0}$, writing $u = \log k = \log d + \log h$, we have
\[
\frac{(\log k)^2}{W_*(k)} = d^{-1 + \alpha_L} h^{-1 + \alpha_L} \sqrt{\log u} \exp\big(Q(u) - \alpha_L u\big).
\]
Summing first over $d$ via Lemma~\ref{lem:shifted-tangent} (with $v = \log h$) and then over $h$ via \eqref{eq:h-sum}, while bounding the finitely many $k$ with $\log k < u_{L_0}$ trivially by $|\langle \chi(k) P_\rho F, H \rangle| \le \|F\|_2 \|H\|_2$ and $(1 + |t(k) - t_L|)^2 = O(1 + L)$, we arrive at
\begin{equation}\label{eq:dist-dual}
\sum_{k \ge 2} \frac{(\log k)^2}{W_*(k)} \big(1 + |t(k) - t_L|\big)^2 \big|\langle \chi(k) P_{e^{-L}} F, H \rangle\big|^2 \lesssim e^{2L} \|F\|_2^2 \|H\|_2^2.
\end{equation}
By density of trigonometric polynomials and Fatou's lemma, \eqref{eq:dist-dual} extends to all $F, H \in L^2(\T^\infty, m_\infty)$. Now set $B := \sup_{m \ge 0} B_m(g)$. Since $k^{-2\sigma} \le 2^{-2\sigma}$ for $k \ge 2$,
\[
\sum_{k \ge 2} \frac{|b_k|^2 W_*(k) k^{-2\sigma}}{\big(1 + |t(k) - t_L|\big)^2} \lesssim 2^{-2\sigma} B \sum_{m=0}^{\infty} \big(1 + |m - t_L|\big)^{-2} \lesssim 2^{-2\sigma} B.
\]
Expanding $g'_\cdot(\sigma) = -\sum_{k \ge 2} b_k (\log k) k^{-\sigma} \chi(k)$ in $\langle g'_\cdot(\sigma) P_{e^{-L}} F, H \rangle$, applying the Cauchy--Schwarz inequality to the factors $\frac{b_k k^{-\sigma} \sqrt{W_*(k)}}{1 + |t(k) - t_L|}$ and $\frac{(\log k)(1 + |t(k) - t_L|)}{\sqrt{W_*(k)}} \langle \chi(k) P_{e^{-L}} F, H \rangle$, and taking the supremum over $\|H\|_2 = 1$ yields \eqref{eq:fixed-scale}.
\end{proof}

\subsection{Shifted analytic powers and essential-norm lower bounds on \texorpdfstring{$\HH^p$}{Hp}}

Before proving Theorem~\ref{thm:Hp-common}, we record two general transfer lemmas that pass $\HH^2$ lower bounds and shift-based essential-norm lower bounds to every finite Hardy exponent $0 < p < \infty$.

\begin{lemma}\label{lem:shifted-power}
Let $0 < p < \infty$, and let $F$ be a Dirichlet polynomial whose Bohr lift is zero-free in the open finite polydisk of its active primes and admits an analytic power $F^{2/p}$ extending continuously to the closed polydisk. Then $F^{2/p} \in \HH^p$ with $\|F^{2/p}\|_{\HH^p}^p = \|F\|_{\HH^2}^2$. Moreover, for every integer $a \ge 1$, setting $b := \lceil a^{p/2} \rceil$, and for every Dirichlet series $g(s) = \sum_{n=2}^{\infty} b_n n^{-s}$ converging absolutely in $\C_0$, we have
\begin{equation}\label{eq:shifted-power}
\int_0^\infty \int_{\T^\infty} \big|(a^{-s} F^{2/p})_\chi(\sigma)\big|^p |g'_\chi(\sigma)|^2 \, dm_\infty(\chi) \, \sigma \, d\sigma \ge \frac{1}{4} \sum_{N \ge 2} \big|[T_g(b^{-s} F)]_N\big|^2,
\end{equation}
where both sides are allowed to be $+\infty$ (and equality holds when $a = b = 1$).
\end{lemma}

\begin{proof}
By continuity of $F^{2/p}$ on the closed finite polydisk, radial scaling $r \in (0, 1)$ followed by uniform approximation by Taylor polynomials produces Dirichlet polynomials converging to $F^{2/p}$ in $L^p(\T^\infty, m_\infty)$ for every $0 < p < \infty$ (including $0 < p < 1$). Thus $F^{2/p} \in \HH^p$, and $\|F^{2/p}\|_{\HH^p}^p = \|F\|_{\HH^2}^2$, with $|(F^{2/p})_\chi(\sigma)|^p = |F_\chi(\sigma)|^2$ for all $\sigma > 0$ and $\chi \in \T^\infty$.

Since $b = \lceil a^{p/2} \rceil \ge a^{p/2}$ and $|\chi(a)| = |\chi(b)| = 1$, we have $a^{-p\sigma} \ge b^{-2\sigma}$ for every $\sigma > 0$. For each fixed $\sigma > 0$, absolute convergence of $g$ in $\C_0$ implies $g'_\cdot(\sigma) \in L^2(\T^\infty, m_\infty)$ with Fourier coefficients $-b_n (\log n) n^{-\sigma}$, while $(b^{-s} F)_\cdot(\sigma)$ is bounded on $\T^\infty$. Applying Parseval's identity in $\T^\infty$ at each $\sigma > 0$, Tonelli's theorem in $\sigma \, d\sigma$ over $(0, \infty)$, and $\int_0^\infty N^{-2\sigma} \sigma \, d\sigma = (4(\log N)^2)^{-1}$ yields
\[
\begin{split}
\int_0^\infty \int_{\T^\infty} \big|(a^{-s} F^{2/p})_\chi(\sigma)\big|^p |g'_\chi(\sigma)|^2 \, dm_\infty(\chi) \, \sigma \, d\sigma &\ge \int_0^\infty \|(b^{-s} F)_\cdot(\sigma) g'_\cdot(\sigma)\|_2^2 \, \sigma \, d\sigma \\
&= \frac{1}{4} \sum_{N \ge 2} \big|[T_g(b^{-s} F)]_N\big|^2,
\end{split}
\]
with equality when $a = b = 1$.
\end{proof}

\begin{lemma}\label{lem:shift-ess}
Let $0 < p < \infty$ and $\rho := \min(1, p)$, and suppose that $T_g$ is bounded on $\HH^p$. If $\{f_j\}_{j \ge 1} \subset \HH^p$ is a sequence of unit vectors of the form $f_j(s) = a_j^{-s} h_j(s)$ with $h_j \in \HH^p$ and integers $a_j \to \infty$, then
\begin{equation}\label{eq:shift-ess}
\|T_g\|_{\ess, \HH^p \to \HH^p} \ge 2^{-1/\rho} \limsup_{j \to \infty} \|T_g f_j\|_{\HH^p}.
\end{equation}
\end{lemma}

\begin{proof}
For every $\varepsilon > 0$, the horizontal translation operator $(S_\varepsilon f)(s) := f(s + \varepsilon)$ is a contraction on $\HH^p$, and $S_\varepsilon f \to f$ in $\HH^p$ as $\varepsilon \downarrow 0$ for every $f \in \HH^p$ (by density of Dirichlet polynomials and contractivity). Fix $\varepsilon > 0$. By \cite[Theorem~2.2]{CWY2026}, $S_\varepsilon : \HH^p \to \HH^p$ is compact. For each fixed $N \ge 1$ and every $j$ with $a_j > N$, approximating $h_j$ by Dirichlet polynomials in $\HH^p$ and using \eqref{eq:coeff-formula} together with continuity of $T_g$ and of the coefficient functional $h \mapsto [h]_N$ on $\HH^p$ (\cite[eq.~(6.2)]{BPS2019}) yields $[T_g f_j]_N = 0$. Consequently, every fixed coefficient of $S_\varepsilon T_g f_j$ tends to $0$ as $j \to \infty$. Since $(T_g f_j)_{j \ge 1}$ is bounded in $\HH^p$, the sequence $(S_\varepsilon T_g f_j)_{j \ge 1}$ is relatively compact in $\HH^p$, and every convergent subsequence has all Dirichlet coefficients equal to $0$ and hence converges to $0$. Therefore,
\[
\|S_\varepsilon T_g f_j\|_{\HH^p} \longrightarrow 0 \qquad (j \to \infty).
\]
Now let $K : \HH^p \to \HH^p$ be any compact linear operator. Passing to a subsequence realizing $\limsup_{j \to \infty} \|T_g f_j\|_{\HH^p}$ and then to a further subsequence along which $K f_j \to v$ in $\HH^p$, we obtain for every $\varepsilon > 0$,
\[
\|S_\varepsilon v\|_{\HH^p} = \lim_{j \to \infty} \|S_\varepsilon (K f_j - T_g f_j)\|_{\HH^p} \le \|T_g - K\|_{\HH^p \to \HH^p}.
\]
Letting $\varepsilon \downarrow 0$ gives $\|v\|_{\HH^p} \le \|T_g - K\|_{\HH^p \to \HH^p}$. By the $\rho$-triangle inequality $\|u + w\|_{\HH^p}^\rho \le \|u\|_{\HH^p}^\rho + \|w\|_{\HH^p}^\rho$,
\[
\|T_g f_j\|_{\HH^p}^\rho \le \|(T_g - K) f_j\|_{\HH^p}^\rho + \|K f_j\|_{\HH^p}^\rho \le \|T_g - K\|_{\HH^p \to \HH^p}^\rho + \|K f_j\|_{\HH^p}^\rho.
\]
Taking the limit along the subsequence yields $\limsup_{j \to \infty} \|T_g f_j\|_{\HH^p}^\rho \le 2 \|T_g - K\|_{\HH^p \to \HH^p}^\rho$, and taking the infimum over all compact linear operators $K$ gives \eqref{eq:shift-ess}.
\end{proof}

\subsection{Proof of Theorem~\ref{thm:Hp-common}}

\begin{proof}[Proof of Theorem~\ref{thm:Hp-common}]
(i) Let $f$ be a Dirichlet polynomial. By separate subharmonicity \cite[Lemma~5.6]{BPS2019}, we have $|f_\chi(\sigma)|^{p/2} \le P_\sigma(|f_\cdot(0)|^{p/2})(\chi)$, while $\||f_\cdot(0)|^{p/2}\|_2^2 = \|f\|_{\HH^p}^p$. By the Carleson embedding characterization \cite[Theorem~5.1]{BPS2019}, to prove \eqref{eq:Hp-upper} for Dirichlet polynomials $g$, it suffices to show that for every $F \in L^2(\T^\infty, m_\infty)$ and every Dirichlet polynomial $g$,
\begin{equation}\label{eq:harmonic-carleson}
\int_0^\infty \|g'_\cdot(\sigma) P_\sigma F\|_2^2 \, \sigma \, d\sigma \lesssim \Big(\sup_{m \ge 0} B_m(g)\Big) \|F\|_2^2
\end{equation}
(since $\sup_{m \ge 0} B_m(g) \le \sum_{k \ge 2} |b_k|^2 W_*(k)$).

Put $B := \sup_{m \ge 0} B_m(g)$. For each Fourier mode $a/b$ ($\gcd(a, b) = 1$), set $\lambda := \log(ab)$. Decompose $F$ orthogonally as $F = \sum_{j \ge L_0} F_j$, where $F_j$ collects the modes with $e^j \le \lambda < e^{j+1}$ for $j > L_0$, and $F_{L_0}$ collects $0 \le \lambda < e^{L_0 + 1}$. Consider first $0 < \sigma \le e^{-L_0}$, and choose the integer $m \ge L_0$ with $e^{-m-1} < \sigma \le e^{-m}$.
\begin{itemize}
\item If $j \le m$, we factor $P_\sigma F_j = P_{e^{-j}} M_{j, \sigma} F_j$, where $M_{j, \sigma}$ multiplies each mode $\lambda$ of $F_j$ by $\exp((e^{-j} - \sigma)\lambda) \le e^e$ (since $\lambda < e^{j+1}$). Applying Lemma~\ref{lem:fixed-scale} with $L = j$ (and $2^{-\sigma} \le 1$) gives
\[
\sigma \|g'_\cdot(\sigma) P_\sigma F_j\|_2 \lesssim e^{j - m} \sqrt{B} \, \|F_j\|_2.
\]
\item If $j > m$, we write $P_\sigma F_j = P_{\sigma/2} (P_{\sigma/2} F_j)$. On $F_j$, the operator $P_{\sigma/2}$ has norm at most $\exp(-\frac{1}{2} e^{j - m - 1})$ since $\lambda \ge e^j$ and $\sigma > e^{-m-1}$. Applying Lemma~\ref{lem:fixed-scale} with $e^{-L} = \sigma/2$ gives
\[
\sigma \|g'_\cdot(\sigma) P_\sigma F_j\|_2 \lesssim \exp\!\big(-\tfrac{1}{2} e^{j - m - 1}\big) \sqrt{B} \, \|F_j\|_2.
\]
\end{itemize}
Define the kernel $K_\ell := e^\ell$ for $\ell \le 0$ and $K_\ell := \exp(-\frac{1}{2} e^{\ell - 1})$ for $\ell > 0$, so that $K \in \ell^1(\Z)$. Using $\int \|A(\sigma)\|_2^2 \, \sigma \, d\sigma = \int (\sigma \|A(\sigma)\|_2)^2 \, \frac{d\sigma}{\sigma}$ and the fact that each interval $(e^{-m-1}, e^{-m}]$ has measure $1$ with respect to $d\sigma / \sigma$, the triangle inequality in $j$ and discrete Young's inequality in $m$ yield
\[
\int_0^{e^{-L_0}} \|g'_\cdot(\sigma) P_\sigma F\|_2^2 \, \sigma \, d\sigma \lesssim B \sum_{m \ge L_0} \left(\sum_{j \ge L_0} K_{j - m} \|F_j\|_2\right)^2 \lesssim B \|F\|_2^2.
\]
For $\sigma \ge e^{-L_0}$, write $P_\sigma = P_{e^{-L_0}} P_{\sigma - e^{-L_0}}$. Since $P_{\sigma - e^{-L_0}}$ is contractive on $L^2(\T^\infty, m_\infty)$, Lemma~\ref{lem:fixed-scale} with $L = L_0$ gives
\[
\int_{e^{-L_0}}^\infty \|g'_\cdot(\sigma) P_\sigma F\|_2^2 \, \sigma \, d\sigma \lesssim e^{2 L_0} B \|F\|_2^2 \int_{e^{-L_0}}^\infty 2^{-2\sigma} \sigma \, d\sigma \lesssim B \|F\|_2^2.
\]
Adding both ranges proves \eqref{eq:harmonic-carleson}. When $g$ and $f$ are Dirichlet polynomials, $T_g f$ is also a Dirichlet polynomial, so the sufficiency argument in the proof of \cite[Theorem~5.1]{BPS2019} applies directly to \eqref{eq:harmonic-carleson} and yields $\|T_g f\|_{\HH^p} \le C_p \sqrt{B} \, \|f\|_{\HH^p} \le C_p (\sum_{k \ge 2} |b_k|^2 W_*(k))^{1/2} \|f\|_{\HH^p}$ for every $0 < p < \infty$. By density of Dirichlet polynomials in $\HH^p$, \eqref{eq:Hp-upper} holds for every Dirichlet polynomial $g$.

Now suppose an infinite series $g$ satisfies $\sum_{n=2}^{\infty} |b_n|^2 W_*(n) < \infty$. As in Theorem~\ref{thm:Wstar-upper}, $g$ converges absolutely in $\C_0$. Let $g_M(s) := \sum_{n=2}^{M} b_n n^{-s}$ be its Dirichlet polynomial truncations. For each fixed $\sigma > 0$, absolute convergence of $g$ in $\C_0$ and $(\log k) k^{-\sigma} \lesssim_\sigma k^{-\sigma/2}$ imply $g'_{M,\chi}(\sigma) \to g'_\chi(\sigma)$ uniformly in $\chi \in \T^\infty$, so applying Fatou's lemma on $(0, \infty) \times \T^\infty$ extends the harmonic Carleson estimate \eqref{eq:harmonic-carleson} from $g_M$ to $g$. Applying \eqref{eq:Hp-upper} to the differences $g_N - g_M$ ($N > M$) gives
\[
\|T_{g_N} - T_{g_M}\|_{\HH^p \to \HH^p} \le C_p \left(\sum_{M < n \le N} |b_n|^2 W_*(n)\right)^{1/2} \longrightarrow 0 \qquad (M, N \to \infty),
\]
so $\{T_{g_M}\}$ is Cauchy in operator (quasi-)norm on $\HH^p$. Because each coefficient functional $h \mapsto [h]_N$ is continuous on $\HH^p$ (see \cite[eq.~(6.2)]{BPS2019}) and the coefficients of $T_{g_M} f$ stabilize eventually to those of $T_g f$ by \eqref{eq:coeff-formula} for every Dirichlet polynomial $f$, the operator limit agrees with $T_g$, and letting $M \to \infty$ in the polynomial bound for $g_M$ yields \eqref{eq:Hp-upper} for $g$. Moreover, under the small-interval oscillation definition of $\VMOA(\C_0)$ used in \cite[Section~6]{CWY2026}, every Dirichlet polynomial $g_M$ is uniformly Lipschitz on $i\R$ and hence belongs to $\DD \cap \VMOA(\C_0)$ (where $\DD$ denotes the class of Dirichlet series converging in some right half-plane); thus each $T_{g_M}$ is compact on $\HH^p$ by \cite[Corollary~6.4]{CWY2026}. Consequently, their limit $T_g$ is also compact on $\HH^p$: for $0 < p < 1$, endowing $\HH^p$ with the complete metric $d(f, h) := \|f - h\|_{\HH^p}^p$, one approximates $T_g$ uniformly on the unit ball by $T_{g_M}$ and extracts a finite $\varepsilon$-net for the image of the unit ball under $T_{g_M}$.

(ii) To transfer the $\HH^2$ lower bound of Lemma~\ref{lem:test-poly} to arbitrary $0 < p < \infty$, consider the polynomial
\[
S_m(z) := \sum_{j=0}^{m} \sin\!\big((j+1)\theta\big) z^j, \qquad \theta := \frac{\pi}{m+2}.
\]
By the sine recurrence $\sin((k+1)\theta) - 2\cos\theta \sin(k\theta) + \sin((k-1)\theta) = 0$, we have the algebraic identity
\[
(1 - 2\cos\theta \, z + z^2) S_m(z) = \sin\theta \, (1 + z^{m+2}).
\]
The right-hand side vanishes only on $\T$, so $S_m$ is zero-free in $\D$ and its zeros on $\T$ are simple. Since $S_m(0) = \sin\theta > 0$, taking the analytic branch of $(1 - z/\zeta)^{2/p}$ on $\D$ equal to $1$ at $z = 0$ for each zero $\zeta \in \T$ of $S_m$ (which extends continuously to $\overline{\D}$) and multiplying by $(\sin\theta)^{2/p}$, we see that the test polynomial $f_L$ of Lemma~\ref{lem:test-poly} satisfies the hypotheses of Lemma~\ref{lem:shifted-power}. Applying \cite[Theorem~5.1]{BPS2019} and Lemma~\ref{lem:shifted-power} with $a = b = 1$, and invoking \eqref{eq:test-lower} (with $j = 1$), we obtain
\[
\|T_{g_L}\|_{\HH^p \to \HH^p} \gtrsim_p \frac{\|T_{g_L} f_L\|_{\HH^2}}{\|f_L\|_{\HH^2}} \gtrsim \left(\sum_{k \in K} W_*(k)^{-1}\right)^{1/2}.
\]
Thus, whenever $W(n)/W_*(n) \to 0$, the uniform estimate with $W$ fails on $\HH^p$. Moreover, let $g = \sum_{j=1}^{\infty} 2^{-j} g_j$ be the single nonnegative-coefficient symbol constructed in the proof of Theorem~\ref{thm:Wstar-lower}(ii) (which converges absolutely in $\C_0$). Since $f_{L_j}$ and every $g_j$ have nonnegative coefficients, \eqref{eq:coeff-formula} gives $[T_g f_{L_j}]_N \ge 2^{-j} [T_{g_j} f_{L_j}]_N$ for all $N \ge 2$. Fix any $0 < p < \infty$. If $T_g$ were bounded on $\HH^p$, then testing \cite[Theorem~5.1]{BPS2019} with $f_{L_j}^{2/p} \in \HH^p$ and applying Lemma~\ref{lem:shifted-power} (with $a = b = 1$) would yield
\[
\|T_g\|_{\HH^p \to \HH^p} \gtrsim_p \frac{1}{\|f_{L_j}\|_{\HH^2}} \left(\sum_{N \ge 2} |[T_g f_{L_j}]_N|^2\right)^{1/2} \ge 2^{-j} \frac{\|T_{g_j} f_{L_j}\|_{\HH^2}}{\|f_{L_j}\|_{\HH^2}} \ge 2^j
\]
for every $j \ge 1$, a contradiction. Hence $T_g$ is unbounded on $\HH^p$ simultaneously for every $0 < p < \infty$.
\end{proof}

\section{Block-wise boundedness, essential norms, and sharpness of the block scale on \texorpdfstring{$\HH^p$}{Hp}}\label{sec:blocks}

In this section, we relax the global weighted sum $\sum_{n \ge 2} |b_n|^2 W_*(n)$ to the unit-scale block masses
\[
B_m(g) := \sum_{n \in I_m} |b_n|^2 W_*(n) \qquad (m \ge 0),
\]
where $I_0 := \{2\} \cup \{n \ge 3 : 0 \le t(n) < 1\}$ and $I_m := \{n \ge 3 : m \le t(n) < m + 1\}$ for $m \ge 1$. We prove that the resulting boundedness, compactness, essential-norm, and scale-sharpness theorems hold on $\HH^p$ for every $0 < p < \infty$, while compactness for all finite $p$ fails to extend to $\HH^\infty$.

\begin{theorem}\label{thm:block-upper}
Suppose that $g(s) = \sum_{n=2}^{\infty} b_n n^{-s}$ satisfies $\sup_{m \ge 0} B_m(g) < \infty$. Then $g$ converges absolutely in $\C_0$, $T_g$ is bounded on $\HH^p$ for every $0 < p < \infty$, and
\begin{equation}\label{eq:block-bounds}
\|T_g\|_{\HH^p \to \HH^p} \lesssim_p \Big(\sup_{m \ge 0} B_m(g)\Big)^{1/2}, \qquad \|T_g\|_{\ess, \HH^p \to \HH^p} \lesssim_p \Big(\limsup_{m \to \infty} B_m(g)\Big)^{1/2}.
\end{equation}
In particular, if $B_m(g) \to 0$ as $m \to \infty$, then $T_g$ is compact on $\HH^p$ for every $0 < p < \infty$.
\end{theorem}

\begin{proof}
Set $B := \sup_{m \ge 0} B_m(g) < \infty$. For all sufficiently large $m$ with $I_m$ nonempty, every integer $n \in I_m$ satisfies $\log n \asymp m^4 / \log(2 + m)$, so for every $\sigma > 0$,
\[
\sum_{n=2}^{\infty} |b_n|^2 W_*(n) n^{-\sigma} \le B \sum_{m=0}^{\infty} \sup_{n \in I_m} n^{-\sigma} < \infty
\]
(taking the supremum over an empty block to be $0$). Writing
\[
|b_n| n^{-\sigma} = \big(|b_n| \sqrt{W_*(n)}\, n^{-\sigma/2}\big)\big(n^{-\sigma/2} / \sqrt{W_*(n)}\big)
\]
and combining the preceding estimate with $\sum_{n=2}^{\infty} n^{-\sigma}/W_*(n) < \infty$ via the Cauchy--Schwarz inequality shows that $g$ converges absolutely in $\C_0$. Moreover, since $W_*(n) \ge n^{1/2}$ for all sufficiently large $n$, summing over blocks gives $g \in \HH^2$.

For any Dirichlet polynomial truncation $g_N(s) := \sum_{n=2}^{N} b_n n^{-s}$, we have $\sup_{m \ge 0} B_m(g_N) \le B$, so \eqref{eq:harmonic-carleson} and the proof of Theorem~\ref{thm:Hp-common}(i) give $\|T_{g_N}\|_{\HH^p \to \HH^p} \lesssim_p \sqrt{B}$ for every $0 < p < \infty$. For each fixed $\sigma > 0$, absolute convergence of $g$ in $\C_0$ implies $g'_{N,\chi}(\sigma) \to g'_\chi(\sigma)$ uniformly in $\chi \in \T^\infty$, so Fatou's lemma extends \eqref{eq:harmonic-carleson} from $g_N$ to $g$. To verify directly that $T_{g_N} f \to T_g f$ in $\HH^p$ for every fixed Dirichlet polynomial $f(s) = \sum_j a_j j^{-s}$, observe that by \eqref{eq:coeff-formula} and $\log k / \log(jk) \le 1$, any symbol $h \in \HH^2$ satisfies $\|T_h f\|_{\HH^2} \le (\sum_j |a_j|) \|h\|_{\HH^2}$; since $g_N \to g$ in $\HH^2$, we have $T_{g_N} f \to T_g f$ in $\HH^2$. For $0 < p \le 2$, this immediately gives convergence in $\HH^p$. For $p > 2$, choose any $q > p$; the uniform polynomial bound gives $\sup_{N, M} \|T_{g_N} f - T_{g_M} f\|_{\HH^q} \lesssim_q \sqrt{B}\,\|f\|_{\HH^q} < \infty$. Since $\|T_{g_N} f - T_{g_M} f\|_{\HH^2} \to 0$ as $M, N \to \infty$, H\"older interpolation between $L^2(\T^\infty, m_\infty)$ and $L^q(\T^\infty, m_\infty)$ shows that $\{T_{g_N} f\}$ is Cauchy in $\HH^p$, and continuity of the coefficient functionals (\cite[eq.~(6.2)]{BPS2019}) together with \eqref{eq:coeff-formula} identifies its $\HH^p$-limit as $T_g f$. Letting $N \to \infty$ in $\|T_{g_N} f\|_{\HH^p} \lesssim_p \sqrt{B}\,\|f\|_{\HH^p}$ and extending by density of Dirichlet polynomials establishes the first inequality in \eqref{eq:block-bounds}.

Finally, truncating $g$ to the blocks $0 \le m \le M$ yields a Dirichlet polynomial $g_{(M)}$ (for which $T_{g_{(M)}}$ is compact on $\HH^p$ by \cite[Corollary~6.4]{CWY2026}), and applying the first inequality in \eqref{eq:block-bounds} to $g - g_{(M)}$ yields
\[
\|T_g\|_{\ess, \HH^p \to \HH^p} \le \|T_g - T_{g_{(M)}}\|_{\HH^p \to \HH^p} \lesssim_p \Big(\sup_{m > M} B_m(g)\Big)^{1/2}.
\]
Letting $M \to \infty$ gives the essential norm estimate in \eqref{eq:block-bounds}. When $B_m(g) \to 0$, $T_{g_{(M)}} \to T_g$ in operator (quasi-)norm on $\HH^p$, so $T_g$ is compact on $\HH^p$ (using the complete metric $d(f, h) = \|f - h\|_{\HH^p}^p$ and finite $\varepsilon$-nets when $0 < p < 1$, as in Theorem~\ref{thm:Hp-common}(i)).
\end{proof}

We next show that neither implication in
\[
\sum_{m=0}^{\infty} B_m(g) < \infty \implies B_m(g) \to 0 \implies \sup_{m \ge 0} B_m(g) < \infty
\]
can be reversed, and that the bounds in \eqref{eq:block-bounds} are sharp on every $\HH^p$ ($0 < p < \infty$).

\begin{proposition}\label{prop:block-examples}
There exists a sequence of Dirichlet polynomials $(g_m)_{m \ge m_0}$ with nonnegative coefficients such that $\operatorname{supp}(g_m) \subset I_m$, $B_m(g_m) = 1$, and for every bounded nonnegative sequence $(d_m)_{m \ge m_0}$, the symbol $g := \sum_{m \ge m_0} d_m g_m$ satisfies, for every $0 < p < \infty$,
\[
\|T_g\|_{\HH^p \to \HH^p} \asymp_p \sup_{m \ge m_0} d_m, \qquad \|T_g\|_{\ess, \HH^p \to \HH^p} \asymp_p \limsup_{m \to \infty} d_m.
\]
In particular, taking $d_m = m^{-1/2}$ gives a symbol $g$ whose operator $T_g$ is compact on $\HH^p$ for every $0 < p < \infty$ while $\sum_m B_m(g) = \infty$, whereas taking $d_m = 1$ gives a symbol $g$ whose operator $T_g$ is bounded and non-compact on $\HH^p$ for every $0 < p < \infty$.
\end{proposition}

\begin{proof}
For each sufficiently large integer $m$, choose $L$ so that $t_L = m + 1/2$. Choosing the constant $c > 0$ in Lemma~\ref{lem:square-free} sufficiently small ensures that $|t(k) - t_L| < 1/2$ on $|\log k - u_L| \le c\Delta_L$, whence $K \subset I_m$. Normalize the polynomial $g_L$ of Lemma~\ref{lem:test-poly} to $g_m$ so that $B_m(g_m) = 1$. Then for $g = \sum_{m \ge m_0} d_m g_m$, we have $B_m(g) = d_m^2$ for $m \ge m_0$ and $B_m(g) = 0$ for $m < m_0$, so Theorem~\ref{thm:block-upper} gives both upper bounds for every $0 < p < \infty$.

Fix $0 < p < \infty$. For the lower bounds, let $f_L$ be the test polynomial of Lemma~\ref{lem:test-poly} associated to $m$ (which satisfies the hypotheses of Lemma~\ref{lem:shifted-power}, as shown in the proof of Theorem~\ref{thm:Hp-common}(ii)). For any integer $b \ge 1$ with $\log b \le x = e^L$, nonnegativity of the coefficients of $g$ and $b^{-s} f_L$, together with Lemma~\ref{lem:test-poly} (with $j = b$), gives
\[
\frac{\|T_g(b^{-s} f_L)\|_{\HH^2}}{\|f_L\|_{\HH^2}} \ge d_m \frac{\langle T_{g_m}(b^{-s} f_L), b^{-s} f_L \rangle_{\HH^2}}{\|f_L\|_{\HH^2}^2} \gtrsim d_m.
\]
Setting $a = b = 1$ in Lemma~\ref{lem:shifted-power} and invoking \cite[Theorem~5.1]{BPS2019} yields $\|T_g\|_{\HH^p \to \HH^p} \gtrsim_p d_m$ for every $m \ge m_0$, hence $\|T_g\|_{\HH^p \to \HH^p} \gtrsim_p \sup_{m \ge m_0} d_m$. For the essential norm lower bound, put $a_m := \lfloor e^L \rfloor$ and $b_m := \lceil a_m^{p/2} \rceil$. Then $a_m \to \infty$ as $m \to \infty$, and for fixed $p$ and sufficiently large $L$ we have $\log b_m \le \frac{p}{2} L + 1 \le e^L = x$. Let $\phi_m := a_m^{-s} f_L^{2/p} / \|f_L\|_{\HH^2}^{2/p} \in \HH^p$ ($\|\phi_m\|_{\HH^p} = 1$), and write
\begin{equation}\label{eq:Ip-def}
I_p(h, \phi) := \int_0^\infty \int_{\T^\infty} |\phi_\chi(\sigma)|^p |h'_\chi(\sigma)|^2 \, dm_\infty(\chi) \, \sigma \, d\sigma.
\end{equation}
When $p = 2$, $I_2(g, \phi_m) = \frac{1}{4}\|T_g \phi_m\|_{\HH^2}^2$, while when $p > 2$, the single-vector estimate $I_p(g, \phi_m) \lesssim_p \|\phi_m\|_{\HH^p}^{p-2} \|T_g \phi_m\|_{\HH^p}^2 = \|T_g \phi_m\|_{\HH^p}^2$ holds by \cite[Proof of Theorem~6.2]{CWY2026}; in both cases Lemma~\ref{lem:shifted-power} gives $\|T_g \phi_m\|_{\HH^p} \gtrsim_p I_p(g, \phi_m)^{1/2} \gtrsim d_m$, and Lemma~\ref{lem:shift-ess} yields $\|T_g\|_{\ess, \HH^p \to \HH^p} \gtrsim_p \limsup_{m \to \infty} d_m$. When $0 < p < 2$, fix any $M \ge m_0$ and set $h := g - g_{(M)} = \sum_{m > M} d_m g_m$. Since $T_{g_{(M)}}$ is compact on $\HH^p$ (\cite[Corollary~6.4]{CWY2026}), we have $\|T_h\|_{\ess, \HH^p \to \HH^p} = \|T_g\|_{\ess, \HH^p \to \HH^p}$, while Theorem~\ref{thm:block-upper} gives $\|T_h\|_{\HH^p \to \HH^p} \lesssim_p \sup_{k > M} d_k$. By the Hardy--Stein and H\"older estimate in \cite[Proof of Theorem~6.2]{CWY2026} together with Lemma~\ref{lem:shifted-power}, for all sufficiently large $m > M$,
\[
d_m^2 \lesssim I_p(h, \phi_m) \lesssim_p \|T_h\|_{\HH^p \to \HH^p}^{2-p} \|T_h \phi_m\|_{\HH^p}^p \lesssim_p \Big(\sup_{k > M} d_k\Big)^{2-p} \|T_h \phi_m\|_{\HH^p}^p.
\]
Taking $\limsup_{m \to \infty}$ and applying Lemma~\ref{lem:shift-ess} to $T_h$ gives
\[
\Big(\limsup_{m \to \infty} d_m\Big)^2 \lesssim_p \Big(\sup_{k > M} d_k\Big)^{2-p} \|T_g\|_{\ess, \HH^p \to \HH^p}^p.
\]
Letting $M \to \infty$ (so $\sup_{k > M} d_k \to \limsup_{m \to \infty} d_m$) yields $\|T_g\|_{\ess, \HH^p \to \HH^p} \gtrsim_p \limsup_{m \to \infty} d_m$ (trivial when $\limsup_{m \to \infty} d_m = 0$, and otherwise obtained by cancelling $(\limsup_{m \to \infty} d_m)^{2-p}$).
\end{proof}

Next, we show that the unit block length in the $t$-coordinate is sharp simultaneously across all finite Hardy exponents.

\begin{theorem}\label{thm:scale-sharp}
Let $\{J_r\}_{r \ge 1}$ be a partition of $[0, \infty)$ into bounded intervals whose lengths $|J_r|$ satisfy $|J_r| \to 0$ as $r \to \infty$. Then there exists a single Dirichlet series $g(s) = \sum_{n=2}^{\infty} b_n n^{-s}$, converging absolutely in $\C_0$, such that
\[
\lim_{r \to \infty} \sum_{t(n) \in J_r} |b_n|^2 W_*(n) = 0,
\]
yet $T_g$ is unbounded on $\HH^p$ simultaneously for every $0 < p < \infty$.
\end{theorem}

\begin{proof}
In the window $K$ of Lemma~\ref{lem:square-free} at parameter $L$, the intersection of any interval $J_r$ (of length $h := |J_r|$) with the $t$-window containing $t(K)$ corresponds in $\log k$ to a subset of an interval of length at most $C h \Delta_L$, and therefore carries probability $O(h/\sqrt{A} + \sqrt{A/L})$ by \eqref{eq:short-interval} (letting $h \downarrow 0$ in \eqref{eq:short-interval} if $J_r$ is a singleton). Since $\Prob(K) \asymp A^{-1/2}$ and the conversion factor between probability mass and $W_*$-weighted mass is comparable across $K$, there is an absolute constant $C_0 > 0$ such that the $W_*$-normalized polynomial $\widetilde{g}_L := g_L / \big(\sum_{k \in K} W_*(k)^{-1}\big)^{1/2}$ (with $g_L$ from Lemma~\ref{lem:test-poly}) puts mass at most $C_0 (|J_r| + A/\sqrt{L})$ into each $J_r$.

Since each $J_r$ is bounded and $|J_r| \to 0$, we have $S_{\max} := \sup_{r \ge 1} |J_r| < \infty$, and for any $\delta > 0$ only finitely many intervals $J_r$ have length $|J_r| \ge \delta$. Because $A/\sqrt{L} \to 0$ as $L \to \infty$, we can inductively choose parameters $L_j \to \infty$ as follows: at step $j$, choose a threshold $\delta_j > 0$ small enough that $C_0 (\delta_j + A/\sqrt{L}) \le 2^{-4j}$ for all sufficiently large $L$, and then take $L_j$ large enough so that $\min_{k \in K_j} \log k \ge j^2$, every $k \in K_j$ has $t(k)$ strictly beyond both the right endpoints of the finitely many intervals $J_r$ with $|J_r| \ge \delta_j$ and all $t$-supports of $K_1, \dots, K_{j-1}$ by a gap exceeding $S_{\max}$. Then no interval $J_r$ meets two distinct $K_j$'s, and the $W_*$-normalized polynomial $\widetilde{g}_{L_j}$ has mass at most $2^{-4j}$ on every $J_r$. Put $g := \sum_{j=1}^{\infty} 2^j \widetilde{g}_{L_j}$. Then on each $J_r$ meeting $K_j$, the fine-block mass of $g$ is at most $2^{2j} \cdot 2^{-4j} = 2^{-2j}$. Given $\varepsilon > 0$, choose $j_0$ such that $2^{-2j} < \varepsilon$ for all $j \ge j_0$. Since $\bigcup_{j < j_0} K_j$ is finite and $\{J_r\}_{r \ge 1}$ is a partition of $[0, \infty)$, only finitely many intervals $J_r$ meet $\bigcup_{j < j_0} K_j$; every remaining $J_r$ carries mass either $0$ or at most $2^{-2j} < \varepsilon$ for some $j \ge j_0$. Hence $\lim_{r \to \infty} \sum_{t(n) \in J_r} |b_n|^2 W_*(n) = 0$. For every $\sigma > 0$, the Cauchy--Schwarz inequality and $W_*(k) = k^{1 - o(1)}$ yield
\[
\sum_{k \in K_j} |[2^j \widetilde{g}_{L_j}]_k| k^{-\sigma} \le 2^j \left(\sum_{k \ge e^{j^2}} \frac{k^{-2\sigma}}{W_*(k)}\right)^{1/2} \lesssim_\sigma 2^j e^{-c \sigma j^2},
\]
which is summable in $j$, so $g$ converges absolutely in $\C_0$. On the other hand, by nonnegativity of coefficients and Lemma~\ref{lem:test-poly}, we have $\big(\sum_{N \ge 2} |[T_g f_{L_j}]_N|^2\big)^{1/2} \ge 2^j \|T_{\widetilde{g}_{L_j}} f_{L_j}\|_{\HH^2} \gtrsim 2^j \|f_{L_j}\|_{\HH^2}$. Fix any $0 < p < \infty$. If $T_g$ were bounded on $\HH^p$, testing \cite[Theorem~5.1]{BPS2019} with $f_{L_j}^{2/p} \in \HH^p$ and applying Lemma~\ref{lem:shifted-power} (with $a = b = 1$) would yield $\|T_g\|_{\HH^p \to \HH^p} \gtrsim_p 2^j$ for every $j \ge 1$, a contradiction. Hence $T_g$ is unbounded on $\HH^p$ simultaneously for every $0 < p < \infty$.
\end{proof}

Finally, we observe that even the global critical-weight condition $\sum_{n=2}^{\infty} |b_n|^2 W_*(n) < \infty$ (which implies compactness on $\HH^p$ for every $0 < p < \infty$) does not imply boundedness on $\HH^\infty$.

\begin{proposition}\label{prop:Hinfty-fail}
There exists a Dirichlet series $g(s) = \sum_{n=2}^{\infty} b_n n^{-s}$ with nonnegative coefficients, converging absolutely in $\C_0$, such that $\sum_{n=2}^{\infty} |b_n|^2 W_*(n) < \infty$ (hence $T_g$ is compact on $\HH^p$ for every $0 < p < \infty$), yet $T_g$ is unbounded on $\HH^\infty$.
\end{proposition}

\begin{proof}
In Proposition~\ref{prop:block-examples}, take $d_m := m^{-1}$ for $m \ge m_0$, so $g := \sum_{m \ge m_0} m^{-1} g_m$ satisfies $\sum_{n=2}^{\infty} |b_n|^2 W_*(n) = \sum_{m \ge m_0} m^{-2} < \infty$. By Theorem~\ref{thm:Hp-common}(i), $g$ converges absolutely in $\C_0$ and $T_g$ is compact on $\HH^p$ for every $0 < p < \infty$. On the other hand, by Proposition~\ref{prop:block-examples} (with $p = 2$), $\|T_{g_m}\|_{\HH^2 \to \HH^2} \gtrsim 1$ uniformly for $m \ge m_0$. Since $\|T_{n^{-s}}\|_{\HH^2 \to \HH^2} = 1$ by \eqref{eq:monomial-norm}, the triangle inequality gives $\sum_{n \in I_m} [g_m]_n \ge \|T_{g_m}\|_{\HH^2 \to \HH^2} \gtrsim 1$. Because $g$ has nonnegative coefficients and $\sum_{m \ge m_0} m^{-1} = \infty$, monotone convergence yields
\[
\lim_{\sigma \downarrow 0} g(\sigma) = \sum_{m \ge m_0} m^{-1} \sum_{n \in I_m} [g_m]_n = +\infty.
\]
Since $T_g 1 = g$, it follows that $g \notin \HH^\infty$, so $T_g$ is unbounded on $\HH^\infty$.
\end{proof}

\section{Matrix characterization for \texorpdfstring{$2$}{2}-homogeneous symbols and same-modulus counterexamples on \texorpdfstring{$\HH^p$}{Hp}}\label{sec:matrix}

In this section, we give a complete characterization of boundedness, compactness, operator norms, and essential norms on $\HH^p$ for every $0 < p < \infty$ for a class of $2$-homogeneous symbols, and use it to show that modulus-only criteria cannot characterize boundedness or compactness in general.

\subsection{A matrix criterion for \texorpdfstring{$2$}{2}-homogeneous symbols on \texorpdfstring{$\HH^p$}{Hp}}

For each integer $r \ge 1$, let $\{p_{r,i}\}_{i=1}^{N_r}$ and $\{q_{r,j}\}_{j=1}^{N_r}$ be two sets of prime numbers such that all prime sets across $r$, $i$, and $j$ are pairwise disjoint. Put
\[
P_r := \min_{1 \le i \le N_r} \log p_{r,i}, \qquad L_r := \min_{1 \le j \le N_r} \log q_{r,j},
\]
and assume the scale separation conditions
\begin{equation}\label{eq:prime-sep}
\max_{1 \le j \le N_r} \log q_{r,j} \le 2 L_r, \qquad (N_r + 2) \max_{1 \le i \le N_r} \log p_{r,i} \le L_r, \qquad P_{r+1} \ge 4 L_r.
\end{equation}
Consider formal $2$-homogeneous Dirichlet series of the form $g = \sum_{r=1}^{\infty} g_r$, where $g_r(s) := \sum_{i,j=1}^{N_r} b_{r,ij} (p_{r,i} q_{r,j})^{-s}$. For each $r \ge 1$, define the linear map $B_r : \C^{N_r} \to \C^{N_r}$ (with input index $i$ and output index $j$) by $(B_r z)_j := \sum_{i=1}^{N_r} b_{r,ij} z_i$, and set its $\ell^\infty \to \ell^2$ norm
\[
M_r := \|B_r\|_{\ell^\infty \to \ell^2} = \sup_{|z_1|, \dots, |z_{N_r}| \le 1} \left(\sum_{j=1}^{N_r} \left|\sum_{i=1}^{N_r} b_{r,ij} z_i\right|^2\right)^{1/2}.
\]
For any Dirichlet polynomial $f$, define $T_g f$ formally by its coefficient formula \eqref{eq:coeff-formula}.

\begin{theorem}\label{thm:matrix}
Under the prime separation conditions \eqref{eq:prime-sep}, let $g = \sum_{r=1}^{\infty} g_r$, and fix any $0 < p < \infty$. Then:
\begin{enumerate}
\item[(i)] The formal operator $T_g$ extends to a bounded operator on $\HH^p$ if and only if $\sum_{r,i,j} |b_{r,ij}|^2 < \infty$ and $\sup_{r \ge 1} M_r < \infty$. In this case, $g$ converges absolutely in $\C_0$, the extension agrees with \eqref{eq:Tg-def}, and
\[
\|T_g\|_{\HH^p \to \HH^p} \asymp_p \|g\|_{\HH^2} + \sup_{r \ge 1} M_r, \qquad \|T_g\|_{\ess, \HH^p \to \HH^p} \asymp_p \limsup_{r \to \infty} M_r.
\]
\item[(ii)] $T_g$ extends to a compact operator on $\HH^p$ if and only if $\sum_{r,i,j} |b_{r,ij}|^2 < \infty$ and $M_r \to 0$ as $r \to \infty$.
\end{enumerate}
\end{theorem}

\begin{proof}
We divide the proof into three steps: a single-block harmonic estimate, multi-block summation for sufficiency and the essential-norm upper bound, and necessity with matching lower bounds.

\emph{Step 1: Single-block harmonic estimate.} Fix a block $r$ and suppress the index $r$ from the notation where convenient. Write $z_i := \chi(p_{r,i})$, $w_j := \chi(q_{r,j})$, and
\[
-g'_{r,\chi}(\sigma) = \sum_{j=1}^{N_r} w_j H_j(z), \qquad H_j(z) := \sum_{i=1}^{N_r} b_{r,ij} \log(p_{r,i} q_{r,j}) (p_{r,i} q_{r,j})^{-\sigma} z_i.
\]
Splitting $\log(p_{r,i} q_{r,j}) = \log p_{r,i} + \log q_{r,j}$ and factoring the diagonal scalings by $\log p_{r,i}$, $\log q_{r,j}$, and $p_{r,i}^{-\sigma}$, $q_{r,j}^{-\sigma}$ on the input and output coordinates of $B_r$, we obtain from \eqref{eq:prime-sep} that
\begin{equation}\label{eq:Hj-bound}
\sup_{z \in \T^{N_r}} \left(\sum_{j=1}^{N_r} |H_j(z)|^2\right)^{1/2} \lesssim L_r M_r e^{-\sigma L_r}.
\end{equation}

Assume first that $F \in L^2(\T^\infty, m_\infty)$ is a trigonometric polynomial depending on finitely many prime coordinates, and expand $P_\sigma F$ in the auxiliary Fourier variables $w = (w_j)_{j=1}^{N_r}$ as $P_\sigma F = \sum_{\mathbf{a} \in \Z^{N_r}} U_{\mathbf{a}} w^{\mathbf{a}}$, where each $U_{\mathbf{a}}$ depends only on the remaining coordinates (including $z$) and incorporates the Poisson factor from $P_\sigma$. Layer $\mathbf{a} \in \Z^{N_r}$ by its $\ell^1$-norm $d := |\mathbf{a}|_1 = \sum_{j=1}^{N_r} |a_j|$. Multiplying $U_{\mathbf{a}} w^{\mathbf{a}}$ by $w_j H_j(z)$ raises the auxiliary degree to $d + 1$ when $a_j \ge 0$ (rising terms) and lowers it to $d - 1$ when $a_j < 0$ (falling terms):
\begin{itemize}
\item \emph{Rising terms:} A fixed output multi-index $\boldsymbol{\gamma}$ with $|\boldsymbol{\gamma}|_1 = d + 1$ can be reached only from $\mathbf{a} = \boldsymbol{\gamma} - \mathbf{e}_j$ with $\gamma_j \ge 1$, of which there are at most $d + 1$ indices $j$. Applying the Cauchy--Schwarz inequality over these $j$, summing over $\boldsymbol{\gamma}$, and using \eqref{eq:Hj-bound} yields a squared $L^2$-norm at most
\[
(d + 1) \sum_{\mathbf{a} : |\mathbf{a}|_1 = d} \sum_{j : a_j \ge 0} \|H_j U_{\mathbf{a}}\|_2^2 \lesssim (d + 1) L_r^2 M_r^2 e^{-2\sigma L_r} \sum_{|\mathbf{a}|_1 = d} \|U_{\mathbf{a}}\|_2^2.
\]
\item \emph{Falling terms:} For a fixed output multi-index $\boldsymbol{\gamma}$ with $|\boldsymbol{\gamma}|_1 = d - 1$, applying the Cauchy--Schwarz inequality pointwise with $\sum_j |H_j(z)|^2$ as the first factor gives
\[
\left|\sum_{j : \gamma_j \le 0} H_j(z) U_{\boldsymbol{\gamma} - \mathbf{e}_j}\right|^2 \le \left(\sum_{j=1}^{N_r} |H_j(z)|^2\right) \sum_{j : \gamma_j \le 0} |U_{\boldsymbol{\gamma} - \mathbf{e}_j}|^2.
\]
Integrating over the remaining coordinates, using \eqref{eq:Hj-bound}, and summing over $|\boldsymbol{\gamma}|_1 = d - 1$, note that each input multi-index $\mathbf{a}$ with $|\mathbf{a}|_1 = d$ has at most $d$ coordinates $a_j < 0$, so it appears at most $d$ times. Thus the falling terms have squared $L^2$-norm at most $C d L_r^2 M_r^2 e^{-2\sigma L_r} \sum_{|\mathbf{a}|_1 = d} \|U_{\mathbf{a}}\|_2^2$.
\end{itemize}
Within each of the rising and falling sums, distinct layers $d$ produce mutually orthogonal outputs. Since $P_\sigma$ damps layer $d$ by at least $e^{-\sigma L_r d}$, summing over $d \ge 0$ and using $\sup_{x \ge 0} \sqrt{x}\, e^{-ux} \lesssim u^{-1/2}$ gives
\begin{equation}\label{eq:single-block-harm}
\begin{split}
\|g'_{r,\cdot}(\sigma) P_\sigma F\|_2 &\lesssim L_r M_r e^{-\sigma L_r} \left(\sup_{d \ge 0} \sqrt{d + 1} \, e^{-\sigma L_r d}\right) \|F\|_2 \\
&\lesssim L_r M_r e^{-\sigma L_r} \big(1 + (\sigma L_r)^{-1/2}\big) \|F\|_2.
\end{split}
\end{equation}
Since $g'_{r,\cdot}(\sigma)$ is a bounded trigonometric polynomial for each fixed $\sigma > 0$, \eqref{eq:single-block-harm} extends by density to all $F \in L^2(\T^\infty, m_\infty)$.

\emph{Step 2: Multi-block harmonic Carleson bound, operator norm, and essential norm.} Assume $\sum_{r,i,j} |b_{r,ij}|^2 < \infty$ and $\sup_r M_r < \infty$. Since $N_r \le L_r / \log 2$ and $L_r$ grows at least geometrically by \eqref{eq:prime-sep}, we have $\sum_{r=1}^{\infty} N_r^2 e^{-2\sigma L_r} < \infty$ for every $\sigma > 0$, so the Cauchy--Schwarz inequality shows that $g$ converges absolutely in $\C_0$.

For any finite block sum $g_{(R)} := \sum_{r=1}^{R} g_r$ and any $F \in L^2(\T^\infty, m_\infty)$, decompose $F = \sum_{h=0}^{\infty} F_h$ orthogonally in $L^2(\T^\infty, m_\infty)$ according to the highest active prime block $h$ (meaning that at least one prime coordinate in block $h$ carries a nonzero Fourier index, with $h = 0$ when no block primes are active). We estimate the $L^2((0, \infty), \sigma \, d\sigma; L^2(\T^\infty, m_\infty))$-norm of $g'_{(R),\cdot}(\sigma) P_\sigma F$ by splitting into three regimes:
\begin{itemize}
\item \emph{Case $r > h$:} For fixed $r$, $P_\sigma (\sum_{h < r} F_h)$ is independent of the block-$r$ coordinates, so multiplying by $g'_{r,\cdot}(\sigma)$ produces outputs whose highest active block is precisely $r$. By orthogonality across $r$, product decomposition of Haar measure $m_\infty$, and $\int_0^\infty \|g'_{r,\cdot}(\sigma)\|_2^2 \, \sigma \, d\sigma = \frac{1}{4}\|g_r\|_{\HH^2}^2$, the squared integral norm of this part is at most $\frac{1}{4} \|g\|_{\HH^2}^2 \|F\|_2^2$.
\item \emph{Case $r < h$:} Here the highest active block of the output remains $h$. The damping factor $e^{-\sigma L_r d}$ in Step~1 arises from the auxiliary coordinates of block $r$, whereas $P_\sigma$ supplies an additional factor $e^{-\sigma P_h}$ from at least one nonzero Fourier frequency in block $h$; since the two prime blocks are disjoint, these factors multiply in \eqref{eq:single-block-harm}. Squaring and integrating over $\sigma \in (0, \infty)$ using
\[
L_r^2 \int_0^\infty \sigma e^{-2\sigma(L_r + P_h)} \big(1 + (\sigma L_r)^{-1/2}\big)^2 \, d\sigma \lesssim \frac{L_r}{P_h},
\]
we find that the integral norm of the $(r, h)$ term is at most $C M_r \sqrt{L_r/P_h} \, \|F_h\|_2$. Since $L_r / P_h \le 4^{-(h - r)}$ by \eqref{eq:prime-sep}, summing over $r < h$ by the triangle inequality and then orthogonally over $h$ bounds this part by $C (\sup_r M_r) \|F\|_2$.
\item \emph{Case $r = h$:} Split $g'_{r,\cdot}(\sigma) P_\sigma F_r$ into the part where block $r$ remains active and the part where all block-$r$ frequencies cancel. The active parts are mutually orthogonal across $r$, and integrating the square of \eqref{eq:single-block-harm} against $\sigma \, d\sigma$ on $(0, \infty)$ bounds each block by $C M_r^2 \|F_r\|_2^2$, giving total squared norm $\lesssim (\sup_r M_r)^2 \|F\|_2^2$. The frequency-cancelled part is the block-$r$ Haar average of $g'_{r,\cdot}(\sigma) P_\sigma F_r$; freezing the remaining coordinates and applying the Cauchy--Schwarz inequality in the block-$r$ variables bounds its $L^2(\T^\infty)$-norm by $\|g'_{r,\cdot}(\sigma)\|_2 \|P_\sigma F_r\|_2 \le \|g'_{r,\cdot}(\sigma)\|_2 \|F_r\|_2$. Integrating in $\sigma \, d\sigma$ gives at most $\frac{1}{2} \|g_r\|_{\HH^2} \|F_r\|_2$; summing over $r$ by the triangle inequality and Cauchy--Schwarz bounds this part by $\frac{1}{2} \|g\|_{\HH^2} \|F\|_2$.
\end{itemize}
Combining all three regimes establishes the harmonic Carleson estimate
\[
\int_0^\infty \|g'_{(R),\cdot}(\sigma) P_\sigma F\|_2^2 \, \sigma \, d\sigma \lesssim \Big(\|g\|_{\HH^2} + \sup_{r \ge 1} M_r\Big)^2 \|F\|_2^2,
\]
uniformly in $R$. By \cite[Theorem~5.1 and Lemma~5.6]{BPS2019}, $\|T_{g_{(R)}}\|_{\HH^p \to \HH^p} \lesssim_p \|g\|_{\HH^2} + \sup_{r \ge 1} M_r$ for every $0 < p < \infty$. Since $g_{(R)} \to g$ in $\HH^2$ and $g$ converges absolutely in $\C_0$, the exact same polynomial approximation and H\"older interpolation argument as in the proof of Theorem~\ref{thm:block-upper} extends the operator norm bound to $T_g$ (which agrees with \eqref{eq:Tg-def}). Applying this norm bound to the tails $g - g_{(R)}$, using \cite[Corollary~6.4]{CWY2026} for the compact polynomial operators $T_{g_{(R)}}$, and noting that $\|g - g_{(R)}\|_{\HH^2} \to 0$ as $R \to \infty$ yields $\|T_g\|_{\ess, \HH^p \to \HH^p} \lesssim_p \limsup_{r \to \infty} M_r$, as well as compactness when $M_r \to 0$.

\emph{Step 3: Necessity and lower bounds.} Suppose that $T_g$ extends to a bounded operator on $\HH^p$. Testing with $f \equiv 1$ gives $g = T_g 1 \in \HH^p$ with $\|g\|_{\HH^p} \le \|T_g\|_{\HH^p \to \HH^p}$. For any fixed triple $(r, i, j)$, setting all prime coordinates other than $p_{r,i}$ and $q_{r,j}$ to $0$ defines a contraction $\Pi_{r,ij}$ on $\HH^p$ (by separate subharmonicity of $|h|^p$ in each variable on Dirichlet polynomials, extended by density). Since all prime sets are pairwise disjoint, $\Pi_{r,ij} g(s) = b_{r,ij} (p_{r,i} q_{r,j})^{-s}$, whence $|b_{r,ij}| = \|\Pi_{r,ij} g\|_{\HH^p} \le \|g\|_{\HH^p}$ uniformly in $r, i, j$. Because $N_r \le L_r / \log 2$ and $L_r$ grows at least geometrically, it follows that $g$ converges absolutely in $\C_0$. Testing \cite[Theorem~5.1]{BPS2019} with $f \equiv 1$ and using Parseval's identity and $\int_0^\infty N^{-2\sigma} \sigma \, d\sigma = (4(\log N)^2)^{-1}$ then yields
\[
\frac{1}{4} \sum_{r=1}^{\infty} \|g_r\|_{\HH^2}^2 = \int_0^\infty \|g'_\cdot(\sigma)\|_2^2 \, \sigma \, d\sigma \lesssim_p \|T_g\|_{\HH^p \to \HH^p}^2,
\]
so $\|g\|_{\HH^2} \lesssim_p \|T_g\|_{\HH^p \to \HH^p}$.

Next, fix a block $r$ and set $C_{r,ij} := b_{r,ij} \big(1 + (\log p_{r,i}) / \log q_{r,j}\big)$, defining $(C_r z)_j := \sum_{i=1}^{N_r} C_{r,ij} z_i$. As the difference operator factors as
\[
(C_r - B_r) z = \operatorname{diag}_j\!\big((\log q_{r,j})^{-1}\big) \, B_r \, \operatorname{diag}_i(\log p_{r,i}) \, z,
\]
its $\ell^\infty \to \ell^2$ norm is at most $\big((\max_i \log p_{r,i}) / L_r\big) M_r \le \frac{1}{N_r + 2} M_r$ by \eqref{eq:prime-sep}, so $\|C_r\|_{\ell^\infty \to \ell^2} \asymp M_r$. By convexity of the $\ell^2$ norm, the supremum defining $\|C_r\|_{\ell^\infty \to \ell^2}$ is attained at a point $z = (z_1, \dots, z_{N_r}) \in \T^{N_r}$. Define
\[
F_r(s) := \prod_{i=1}^{N_r} (1 + \bar{z}_i p_{r,i}^{-s}), \qquad P_j(s) := \sum_{i=1}^{N_r} C_{r,ij} p_{r,i}^{-s}.
\]
On $\T^{N_r}$, the probability density $|F_r|^2 / \|F_r\|_{\HH^2}^2$ has mean $z_i/2$ in the $i$-th coordinate, so Jensen's inequality gives
\[
\sum_{j=1}^{N_r} \|P_j F_r\|_{\HH^2}^2 \ge \frac{1}{4} \|F_r\|_{\HH^2}^2 \sum_{j=1}^{N_r} \left|\sum_{i=1}^{N_r} C_{r,ij} z_i\right|^2 \gtrsim M_r^2 \|F_r\|_{\HH^2}^2.
\]
For any integer $b \ge 1$ with $\log b \le L_r$, grouping by $j$ gives
\[
-g_r'(s) b^{-s} F_r(s) = \sum_{j=1}^{N_r} (\log q_{r,j}) (b q_{r,j})^{-s} P_j(s) F_r(s).
\]
Every output index $N$ in the $j$-th summand is of the form $N = b \cdot n$ where $n$ contains $q_{r,j}$ to exponent $1$ and at most $N_r + 1$ primes from $\{p_{r,i}\}$ (counted with multiplicity). Distinct $j$ generate pairwise disjoint output supports, and \eqref{eq:prime-sep} gives $\log N \le \log b + \log q_{r,j} + (N_r + 1) \max_i \log p_{r,i} \le 4 L_r \le 4 \log q_{r,j}$. Dividing each output coefficient by $\log N$ via \eqref{eq:coeff-formula} therefore yields
\[
\|T_{g_r}(b^{-s} F_r)\|_{\HH^2}^2 \ge \frac{1}{16} \sum_{j=1}^{N_r} \|P_j F_r\|_{\HH^2}^2 \gtrsim M_r^2 \|F_r\|_{\HH^2}^2.
\] For the full symbol $g$, projecting onto output indices of the form $b \cdot n$ where $n$ is composed exclusively of primes from $\{p_{r,i}\}_{i=1}^{N_r}$ together with exactly one prime $q_{r,j}$ appearing to exponent $1$ cancels all other blocks $r' \ne r$ (since $b \cdot n = k' \cdot b \cdot m \iff n = k' m$, which is impossible when $k'$ contains primes from block $r' \ne r$). Therefore
\[
\left(\sum_{N \ge 2} \big|[T_g(b^{-s} F_r)]_N\big|^2\right)^{1/2} \ge \|T_{g_r}(b^{-s} F_r)\|_{\HH^2} \gtrsim M_r \|F_r\|_{\HH^2}.
\]
Each factor $1 + \bar{z}_i w_i$ of $F_r$ is zero-free in $\D$ with a simple zero on $\T$, so $F_r$ satisfies the hypotheses of Lemma~\ref{lem:shifted-power}. Applying \cite[Theorem~5.1]{BPS2019} and Lemma~\ref{lem:shifted-power} with $a = b = 1$ gives $\|T_g\|_{\HH^p \to \HH^p} \gtrsim_p M_r$, proving the boundedness characterization and $\|T_g\|_{\HH^p \to \HH^p} \asymp_p \|g\|_{\HH^2} + \sup_r M_r$. Finally, set $a_r := \lfloor e^{P_r / (p + 1)} \rfloor$ and $b_r := \lceil a_r^{p/2} \rceil$. Since $P_r \to \infty$ by \eqref{eq:prime-sep}, we have $a_r \to \infty$, and for all sufficiently large $r$ we have $\log b_r \le \frac{p}{2(p + 1)} P_r + 1 \le P_r \le L_r$. Let $\psi_r := a_r^{-s} F_r^{2/p} / \|F_r\|_{\HH^2}^{2/p} \in \HH^p$ ($\|\psi_r\|_{\HH^p} = 1$). When $p \ge 2$, the same single-vector estimate for \eqref{eq:Ip-def} from \cite[Proof of Theorem~6.2]{CWY2026} (or Parseval's identity for $p = 2$) together with Lemma~\ref{lem:shifted-power} gives $\|T_g \psi_r\|_{\HH^p} \gtrsim_p I_p(g, \psi_r)^{1/2} \gtrsim M_r$ for all sufficiently large $r$, whence Lemma~\ref{lem:shift-ess} yields $\|T_g\|_{\ess, \HH^p \to \HH^p} \gtrsim_p \limsup_{r \to \infty} M_r$. When $0 < p < 2$, fix any $R \ge 1$ and set $h := g - g_{(R)} = \sum_{r > R} g_r$. Since $T_{g_{(R)}}$ is compact on $\HH^p$ (\cite[Corollary~6.4]{CWY2026}), we have $\|T_h\|_{\ess, \HH^p \to \HH^p} = \|T_g\|_{\ess, \HH^p \to \HH^p}$, while Step~2 gives $\|T_h\|_{\HH^p \to \HH^p} \lesssim_p \|g - g_{(R)}\|_{\HH^2} + \sup_{k > R} M_k$. By \cite[Proof of Theorem~6.2]{CWY2026} and Lemma~\ref{lem:shifted-power}, for all sufficiently large $r > R$,
\[
M_r^2 \lesssim I_p(h, \psi_r) \lesssim_p \|T_h\|_{\HH^p \to \HH^p}^{2-p} \|T_h \psi_r\|_{\HH^p}^p \lesssim_p \Big(\|g - g_{(R)}\|_{\HH^2} + \sup_{k > R} M_k\Big)^{2-p} \|T_h \psi_r\|_{\HH^p}^p.
\]
Taking $\limsup_{r \to \infty}$ and applying Lemma~\ref{lem:shift-ess} to $T_h$ gives
\[
\Big(\limsup_{r \to \infty} M_r\Big)^2 \lesssim_p \Big(\|g - g_{(R)}\|_{\HH^2} + \sup_{k > R} M_k\Big)^{2-p} \|T_g\|_{\ess, \HH^p \to \HH^p}^p.
\]
Letting $R \to \infty$ (since $\|g - g_{(R)}\|_{\HH^2} \to 0$) yields $\|T_g\|_{\ess, \HH^p \to \HH^p} \gtrsim_p \limsup_{r \to \infty} M_r$ (trivial when $\limsup_{r \to \infty} M_r = 0$, and otherwise cancelling $(\limsup_{r \to \infty} M_r)^{2-p}$) and completes the proof of (i) and (ii).
\end{proof}

\subsection{Same-modulus counterexamples and minimal homogeneity degree}

\begin{theorem}\label{thm:same-modulus}
There exist two $2$-homogeneous Dirichlet series $g_+(s) = \sum_{n=2}^{\infty} b_n^+ n^{-s}$ and $g_-(s) = \sum_{n=2}^{\infty} b_n^- n^{-s}$, both converging absolutely in $\C_0$ and satisfying $|b_n^+| = |b_n^-|$ for every $n \ge 2$, such that:
\begin{enumerate}
\item[(i)] $T_{g_+}$ is unbounded on $\HH^p$ for every $0 < p < \infty$;
\item[(ii)] $T_{g_-}$ is compact on $\HH^p$ for every $0 < p < \infty$, while $\sup_{m \ge 0} B_m(g_-) = \infty$.
\end{enumerate}
\end{theorem}

\begin{proof}
Set $N_r := 2^r$ for $r \ge 1$. By the prime number theorem, $\pi(2X) - \pi(X) \to \infty$ as $X \to \infty$, so we may inductively choose pairwise disjoint prime sets $\{p_{r,i}\}_{i=1}^{N_r}$ and $\{q_{r,j}\}_{j=1}^{N_r}$ satisfying \eqref{eq:prime-sep}. Let $H_r = (h_{ij})$ be the $N_r \times N_r$ Hadamard matrix defined recursively by $H_0 := (1)$ and $H_{r+1} := \begin{pmatrix} H_r & H_r \\ H_r & -H_r \end{pmatrix}$, so that $h_{ij} \in \{1, -1\}$ and $H_r H_r^* = N_r I$. Define $g_+$ and $g_-$ as in Theorem~\ref{thm:matrix} with block coefficients
\[
b_{r,ij}^+ := N_r^{-5/4}, \qquad b_{r,ij}^- := N_r^{-5/4} h_{ij} \qquad (1 \le i, j \le N_r).
\]
Clearly $|b_{r,ij}^+| = |b_{r,ij}^-|$, and the squared $\HH^2$-norm of the $r$-th block is $N_r^2 \cdot N_r^{-5/2} = N_r^{-1/2}$, which is summable in $r$. By the Cauchy--Schwarz inequality and the convergence estimate in Step~2 of Theorem~\ref{thm:matrix}, for every $\sigma > 0$,
\[
\sum_{r,i,j} |b_{r,ij}^{\pm}| (p_{r,i} q_{r,j})^{-\sigma}
\le \Big(\sum_{r=1}^{\infty} N_r^{-1/2}\Big)^{1/2} \Big(\sum_{r=1}^{\infty} N_r^2 e^{-2\sigma L_r}\Big)^{1/2} < \infty,
\]
since $N_r = 2^r$, $N_r \le L_r / \log 2$, and $L_{r+1} \ge 4 L_r$ (which applies equally to the symbol $g_+$ corresponding to the unbounded operator). Hence both $g_+$ and $g_-$ belong to $\HH^2$ and converge absolutely in $\C_0$.

For $g_+$, taking $z_i = 1$ for all $i$ achieves the supremum and gives $M_r(g_+) = N_r^{-5/4} (N_r \cdot N_r^2)^{1/2} = N_r^{1/4} \to \infty$. For $g_-$, since $H_r$ scales the $\ell^2$ norm by $\sqrt{N_r}$, we have
\[
M_r(g_-) = N_r^{-5/4} \sup_{|z_i| \le 1} \|H_r z\|_{\ell^2} = N_r^{-5/4} \cdot \sqrt{N_r} \cdot \sqrt{N_r} = N_r^{-1/4} \longrightarrow 0.
\]
By Theorem~\ref{thm:matrix}, $T_{g_+}$ is unbounded on $\HH^p$ while $T_{g_-}$ is compact on $\HH^p$, for every $0 < p < \infty$. Finally, for any $n = p_{r,i} q_{r,j}$ in a sufficiently large block $r$, we have $W_*(n) \ge n^{1/2}$ and $\log n \ge L_r \ge (N_r + 2) \log 2$, so
\[
|b_{r,ij}^-|^2 W_*(n) \ge N_r^{-5/2} n^{1/2} \ge N_r^{-5/2} 2^{(N_r + 2)/2} \longrightarrow \infty
\]
as $r \to \infty$. Thus even single terms of $g_-$ have unbounded $W_*$-mass, whence $\sup_{m \ge 0} B_m(g_-) = \infty$.
\end{proof}

\begin{remark}\label{rem:degree-two}
Homogeneity degree $2$ is the minimal degree at which the separation in Theorem~\ref{thm:same-modulus} can occur on any $\HH^p$ ($0 < p < \infty$). Constant symbols have zero derivative. For $1$-homogeneous (prime-supported) symbols $g_1, g_2$ with $|b_p^{(1)}| = |b_p^{(2)}|$ for all primes $p$, choose a character $\chi \in \T^\infty$ such that $b_p^{(2)} = \chi(p) b_p^{(1)}$ whenever $b_p^{(1)} \ne 0$, and extend $\chi$ completely multiplicatively to $\N$. By translation invariance of Haar measure $m_\infty$ on $\T^\infty$, the operator $(U_\chi f)(s) := f_\chi(s)$ is an isometric isomorphism on $\HH^p$ for every $0 < p < \infty$, and \eqref{eq:coeff-formula} gives $U_\chi T_{g_1} U_\chi^{-1} = T_{g_2}$. Hence $T_{g_1}$ and $T_{g_2}$ have the exact same boundedness, operator norm, essential norm, and compactness on every $\HH^p$. For general symbols, Theorem~\ref{thm:same-modulus} demonstrates that a complete characterization of boundedness or compactness on $\HH^p$ must necessarily depend on the phase structure of the Dirichlet coefficients.
\end{remark}

\end{document}